\documentclass[11pt]{article}
\usepackage{import}
\usepackage{styles/parent}
\usepackage{float}     
\usepackage{flafter}     
\usepackage{placeins}     
  
\pgfplotsset{compat=1.18}

\usepackage{csquotes}
\usepackage[
  backend=biber,
  style=authoryear,
  sorting=nyt,
  maxcitenames=2,
  mincitenames=1,
  maxbibnames=99,
  minbibnames=99,
  uniquelist=false,
  uniquename=false,
  giveninits=true,
  dashed=false,
  mergedate=basic,
  isbn=false,
  doi=false,
  eprint=false,
  url=true 
]{biblatex}
\DeclareNameAlias{sortname}{family-given}

\DeclareDelimFormat[bib]{multinamedelim}{\addcomma\space}
\DeclareDelimFormat[bib]{finalnamedelim}{\addcomma\space}

\DeclareFieldFormat[article,unpublished,misc,report]{title}
  {\MakeSentenceCase*{#1}}
\DeclareFieldFormat[article]{journaltitle}{\mkbibemph{#1}}
\DeclareFieldFormat[article]{volume}{#1}
\DeclareFieldFormat[article]{number}{\mkbibparens{#1}}
\DeclareFieldFormat[article]{pages}{#1}
\DeclareFieldFormat{url}{\url{#1}}

\DeclareBibliographyDriver{article}{%
  \usebibmacro{bibindex}%
  \usebibmacro{begentry}%
  \usebibmacro{author/translator+others}%
  \setunit{\addspace}%
  \usebibmacro{title}%
  \newunit\newblock
  \iffieldundef{shortjournal}
    {\printfield[journaltitle]{journaltitle}}
    {\printfield[journaltitle]{shortjournal}}%
  \setunit{\addspace}%
  \printfield{volume}%
  \printfield{number}%
  \setunit{\addcolon}%
  \printfield{pages}%
  \usebibmacro{finentry}}

\DeclareBibliographyDriver{unpublished}{%
  \usebibmacro{bibindex}%
  \usebibmacro{begentry}%
  \usebibmacro{author}%
  \setunit{\addspace}%
  \usebibmacro{title}%
  \newunit\newblock
  \printfield{howpublished}%
  \newunit\newblock
  \iftoggle{bbx:url}{\printfield{url}}{}%
  \usebibmacro{finentry}}

\DeclareBibliographyDriver{book}{%
  \usebibmacro{bibindex}%
  \usebibmacro{begentry}%
  \usebibmacro{author/editor+others/translator+others}%
  \setunit{\addspace}%
  \usebibmacro{title}%
  \setunit{\addcomma\space}%
  \printfield{edition}%
  \setunit{\addspace}%
  \ifboolexpr{test {\iflistundef{publisher}} and test {\iflistundef{location}}}
    {}
    {\printtext[parens]{%
       \printlist{publisher}%
       \setunit{\addcomma\space}%
       \printlist{location}}}%
  \usebibmacro{finentry}}

\usepackage{cleveref} %
\usepackage{etoc} %
     
\title{Replenishment Timing and the Value of Information Sharing%
  \thanks{This version: December 30, 2026.}} 
\author{%
  Charlie X. Wen\thanks{Department of Technology, Operations and Statistics, NYU Stern.
    \href{mailto:xw3728@stern.nyu.edu}{xw3728@stern.nyu.edu}}%
  \and
  Clifford M. Hurvich\thanks{Department of Technology, Operations and Statistics, NYU Stern.
    \href{mailto:churvich@stern.nyu.edu}{churvich@stern.nyu.edu}}%
  \and
  Yichen Zhang\thanks{Department of
    Quantitative Methods,
    Purdue Daniels. \href{mailto:zhang@purdue.edu}{zhang@purdue.edu}}%
}
\date{} 
\begin{document}  
\maketitle
   
\begin{abstract}
\setstretch{1.38}
\textbf{\textit{Problem definition:}}
A retailer's replenishment rule determines both when goods
arrive and what the supplier can learn from orders.
We study how the timing of replenishment responses to
demand shapes retailer inventory performance, supplier
forecast accuracy, and the value of information sharing
in a coordinated supply chain.

\textbf{\textit{Methodology/results:}}
For stationary MA(1) and AR(1) demand, we characterize
the exact trade-offs between retailer inventory variability
and supplier forecast accuracy, with and without demand
sharing.
Our analysis distinguishes two complementary mechanisms:
selective smoothing, which shapes how strongly demand
fluctuations at different time scales are transmitted
into orders and determines the associated replenishment
timing, and Blaschke timing, which enables further
timing adjustments without changing the magnitude of
order fluctuations at any time scale.  
We show that Blaschke timing can improve delivery
alignment without compromising the supplier's order-only
forecast accuracy, and that the resulting inventory
benefits can change the optimal selective smoothing
strategy. 
While prior research links the value of information sharing
to whether demand history can be recovered from orders,
we show that preserving this ability can conflict with
optimal replenishment design.
Information loss can therefore arise as an optimal
consequence of coordinated replenishment design.

\textbf{\textit{Managerial implications:}}
We establish operating cost lower bounds for conventional
smoothing rules and show that parameter tuning alone
cannot generally overcome their structural limitations.
Demand sharing can have zero operating value while
optimal replenishment design offers substantial savings.
Under strong demand reversals, however, demand sharing
generates positive absolute savings even when firms
prioritize retailer inventory performance.

\end{abstract}

{       
\footnotesize   
\etocsettagdepth{main}{\the\value{tocdepth}} 
\etocsettagdepth{appendix}{none}  
}
\etocdepthtag{main}

\section{Introduction}
When customer demand rises unexpectedly, the retailer assesses what
the increase signals about demand over the next few days and decides how much to order today and in subsequent periods. 
These decisions affect both the retailer's inventory and the supplier's cost of
filling orders. 
The supplier must commit regular production before seeing the next order, so it uses its forecast to decide how much stock
to have ready. If the order exceeds that amount, the supplier
expedites the shortfall. If the order is smaller, the supplier carries
the excess stock \parencite{caldentey2024information}.
A replenishment
decision that lowers the retailer's inventory cost may raise
the supplier's operating cost. 
How accurately the supplier can forecast from orders depends on how
the retailer spreads its response to demand across order periods
\parencite{lee1997information}. A replenishment rule preserves
\emph{demand recovery} if the supplier can infer current and past
customer demand from the orders it has seen. Under such a rule, access
to demand gives the supplier the same forecast accuracy as order
history alone. When the rule obscures part of that history, sharing
demand can help the supplier anticipate how past demand surprises will
affect future orders \parencite{lee2000value}. The resulting savings
in holding and expediting costs can change which replenishment rule
is best for the supply chain.
 \begin{figure}[!htbp]
 \centering
 \captionsetup{font=small,labelfont=bf,justification=raggedright,
  singlelinecheck=false,width=0.96\linewidth,skip=6pt}
 \includegraphics[width=0.85\linewidth]{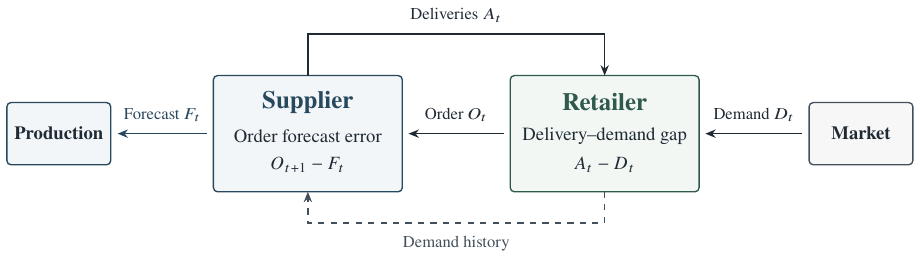}
\caption{Inventory and production in the two-stage
supply chain. The delivery--demand gap $A_t-D_t$
determines the change in retailer net inventory,
while the next-order forecast error $O_{t+1}-F_t$
captures the supplier's production uncertainty.
The dashed arrow represents demand sharing under
full information (FI).}
 \label{fig:supply-chain-structure}
\end{figure}

Consider a retailer whose demand tends to reverse from one day to
the next, as when a promotion pulls purchases forward
\parencites[Remark~4.2]{gaur2005information}.
With AR(1) demand and autocorrelation $\rho=-0.8$, an unexpected
one-unit increase in today's demand leaves inventory one unit below
plan but lowers tomorrow's demand forecast by $0.8$ units. The
retailer's order-up-to rule therefore adds just $0.2$ units to today's
order. Those units arrive tomorrow and bring expected end-of-day
inventory back to plan. The rule puts $20\%$ weight on today's demand
and $80\%$ on yesterday's.
We compare it with
a demand-recovering rule that reverses these weights. 
The two rules generate the same order variance and the same
traditional bullwhip ratio.
We evaluate both rules under two information regimes:
no sharing (NS), when the supplier observes only orders, and
full information (FI), when it also observes customer demand.
\begin{figure}[!htbp]    
 \centering
 \captionsetup{font=small,labelfont=bf,justification=raggedright,
  singlelinecheck=false,width=0.96\linewidth,skip=6pt}
 \includegraphics[width=0.9\linewidth]{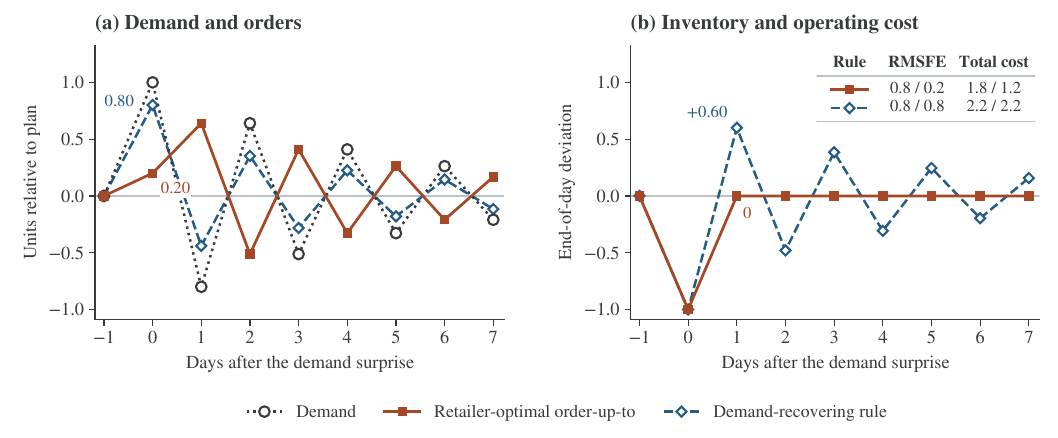}
\caption{\textbf{Replenishment timing, inventory,
and operating cost.}
Demand and order responses (a) and end-of-day inventory
(b) following a one-unit demand surprise on day~0
under reversing demand ($\rho=-0.8$).
The inset reports NS/FI next-order RMSFE in units of
$\sigma_u$ and operating cost in units of $K_S\sigma_u$,
at equal retailer and supplier cost weights.}
 \label{fig:intro-anticipation-information} 
\end{figure} 
The two replenishment rules share more than the same total order
variance. They also have the same \emph{order spectrum}, which
describes how order variability is distributed across different
time scales, from day-to-day fluctuations to longer
cycles.
What distinguishes the two rules is their \emph{replenishment
timing}: when order fluctuations occur relative to customer demand.
Figure~\ref{fig:intro-anticipation-information} illustrates
the operational consequences of this distinction.
A simple swap of the two order weights transforms the
demand-recovering rule into the order-up-to rule, shifting
much of the replenishment response from today's order to
tomorrow's while preserving the order spectrum (panel~(a)).
Given a fixed delivery lead time, this change in timing brings
deliveries into closer alignment with demand and reduces
retailer inventory variability (panel~(b)).
The supplier forecasts equally well under the two
rules from order history alone. Sharing demand improves its
forecast under the order-up-to rule because the supplier can
anticipate more of the order response the retailer has deferred.
Under the demand-recovering rule, order history already provides
that information.
The comparison shows that even replenishment rules
with identical order spectra can have substantially
different consequences for supply chain performance.
Although the order-up-to rule minimizes retailer
inventory variability, coordinated replenishment design
must account for both the magnitude and timing of the
order response to demand.
We ask two questions.

\emph{How do demand dynamics shape optimal coordinated
replenishment design?
How much further does demand sharing reduce operating cost?}

We study a coordinated retailer--supplier system with 
stationary Gaussian demand. The firms choose a causal
linear replenishment rule to minimize combined operating
cost, separately with and without demand sharing
\parencite{caldentey2019inventory,caldentey2024information}.
Because a replenishment rule can spread the response
to a demand innovation across arbitrarily many future
orders, policy design is an infinite-dimensional
optimization problem.
We characterize this problem through the inventory--forecast
frontier: the lowest retailer inventory variability the
firms can attain or approach at each limit on the
supplier's next-order forecast error\relax.
With shared demand, the forecast limit constrains only
the immediate order response to a new demand innovation.
With order history alone, forecast accuracy depends on
the entire sequence of order responses.

We distinguish two complementary mechanisms of
coordinated replenishment design: \emph{selective smoothing}
and \emph{Blaschke timing}. Selective smoothing shapes
how strongly demand fluctuations at different time scales
are transmitted into orders, thereby influencing the
supplier's ability to forecast orders from order history.
Blaschke timing redistributes the replenishment response
across periods, but prevents the supplier from recovering the full demand history from orders.
An inner--outer factorization allows us to separate
these two mechanisms. The outer factor determines
the order spectrum and provides the demand-recovering
timing associated with that spectrum. A nonconstant Blaschke inner factor enables Blaschke timing.
We identify two economic motives for Blaschke timing.
The first is \emph{delivery alignment}. When demand
innovations affect customer demand across multiple
delivery dates, redistributing the replenishment
response can bring deliveries closer to when customers
need them. Such timing
adjustments can reduce retailer inventory variability
without changing the order spectrum or the supplier's
order-only forecast error. We characterize when this
inventory benefit arises and quantify the largest
possible improvement (\cref{prop:blaschke-help}).
The second motive is \emph{forecast-driven deferral}.
With demand sharing, the supplier observes today's
demand innovation before planning production for
tomorrow's order. Shifting part of the replenishment
response into tomorrow's order therefore improves
the supplier's forecast, potentially at the cost of
greater retailer inventory variability
(\cref{prop:org_ar1_fi_frontier,prop:org_ma1_fi_frontier}).

We next characterize how the firms should design
selective smoothing and Blaschke timing jointly.
Without demand sharing, the firms need not broadly
reduce order fluctuations to improve the supplier's
forecast. Instead, they can concentrate additional
attenuation around a carefully selected demand cycle.
We refer to this strategy as \emph{concentrated attenuation},
where a given amount of additional log attenuation is
placed in an increasingly narrow band around a targeted
cycle. Our analysis characterizes the inventory burden
associated with this forecast improvement and determines
which demand cycle the firms should target.
Demand dynamics determine whether selective smoothing
alone is sufficient. Under MA(1) demand, additional
Blaschke timing at a given spectrum increases retailer
inventory variability, so the no-sharing problem reduces
to optimizing selective smoothing. Under AR(1) demand,
Blaschke timing can improve delivery alignment without
compromising the supplier's order-only forecast accuracy.
The firms must therefore choose the two adjustments
jointly: the outer response determines the potential
inventory benefits of retiming, while those benefits
can change which demand cycle is worth attenuating.
We establish that it suffices to concentrate attenuation
around a single demand cycle. Whenever such concentration
is optimal, the regular replenishment weights cancel
the demand fluctuation at the targeted cycle, while
concentrated attenuation around that cycle further
improves the supplier's forecast
(\cref{prop:ar1-one-cycle-concentration,prop:ar1-singular-support-outer-root-matching}).
For a given amount of attenuation, targeting the
two-period alternating cycle imposes the smallest
direct inventory burden. Under strong demand reversal,
however, the delivery-alignment benefits of Blaschke
timing can make a longer cycle preferable.
Indeed, whenever the optimal no-sharing design
concentrates attenuation around a longer cycle,
it also uses Blaschke timing.
If the firms require demand recovery, the optimal concentration
target is always the alternating cycle 
(\cref{prop:vois-recovery-lower-bound}).
Demand recovery thus emerges as an endogenous property
of optimal replenishment design. Under MA(1) demand and AR(1) demand with
$\rho\geq-1/2$, preserving demand recovery does not
restrict the optimal no-sharing frontier. Under stronger
demand reversals, the inventory benefits of Blaschke
timing can justify relinquishing demand recovery. We characterize
the exact inventory--forecast frontiers and the conditions
under which their values can be attained or approached
(\cref{nsproof:thm:ma,thm:ar1-ns-frontier}).

Finally, we quantify the operating benefits of these replenishment mechanisms. Moving-average, binomial, and exponential smoothing rules distribute the replenishment response across order periods to reduce the uncertainty the supplier faces when forecasting future orders \parencite{dejonckheere2003measuring,
balakrishnan2004coordinating,caldentey2026binomial}. Their smoothing parameters must be selected to balance the retailer's inventory costs against the supplier's forecast-related costs. Our analysis characterizes the optimal selective smoothing, establishing a lower bound for these and other demand-recovering replenishment policies.
Our comparisons identify two structural limitations of conventional smoothing rules. Under strong demand reversals, preserving demand recovery restricts delivery alignment. Under persistent demand, conventional smoothing rules use nonnegative replenishment weights, whereas inventory minimization may require ordering more than current demand following an increase in demand to anticipate its continuation. These limitations cannot generally be overcome simply by tuning the parameters of existing smoothing rules.
Optimal replenishment design without sharing provides
the relevant benchmark for evaluating the operating
value of demand information.
Whether the retailer-optimal order-up-to rule preserves
demand recovery is insufficient to determine the value
of sharing under coordinated replenishment design
\parencite{gaur2005information}.
Instead, whether sharing generates positive operating
savings depends on the recovery property of the jointly
optimized FI replenishment rule.
We characterize the cost ratios at which sharing
generates positive operating savings
(\cref{prop:vois-recovery-cutoffs}).
Our results show that demand sharing can have zero
operating value while replenishment optimization
continues to offer substantial savings. Conversely,
under strong demand reversal, even optimal replenishment
design without sharing cannot eliminate the positive
absolute value of demand information as retailer
inventory costs become dominant.
For example, under AR(1) demand with $\rho=-0.9$
and equal retailer and supplier cost weights,
optimizing replenishment without sharing reduces
operating cost by approximately $25\%$ relative to
the retailer-optimal order-up-to rule. Sharing demand
and reoptimizing saves a further $29\%$ relative to
the optimized no-sharing benchmark
(Section~\ref{sec:vois-alternating-store-groups}).

Section~\ref{sec:related-literature} positions our study in
the literature.
Section~\ref{sec:econsetup-model} introduces the economic
model and separates the order spectrum from replenishment
timing.
Section~\ref{subsec:fi-magnitude-phase} characterizes optimal
replenishment under full information and identifies two
motives for Blaschke timing.
Section~\ref{subsec:ma1-ar1-outer-comparison} establishes when
order history can substitute for shared demand and how the
firms jointly choose selective smoothing and Blaschke timing
under no sharing.
Section~\ref{subsec:vois-results} quantifies the operating
savings from optimizing replenishment without sharing and
the additional savings from sharing demand.

\FloatBarrier

\section{Our Position in the Literature}
\label{sec:related-literature}

\subsection{Order smoothing, forecasting, and replenishment timing}
The bullwhip literature examines how replenishment
decisions amplify demand fluctuations as they propagate
upstream \parencite{sterman1989modeling,lee1997information}.
Subsequent work shows that order variability alone is
an incomplete measure of supply chain performance.
\textcite{chen2009information} distinguish order variability
from the uncertainty the supplier faces when planning
production and show that reducing the latter can lower
supply chain costs even when order variability increases.
\textcite{bray2012information,bray2015production}
emphasize the importance of how far in advance firms
learn about demand changes.
These studies motivate replenishment rules that target
the unpredictable component of orders
\parencite{caldentey2024managing,caldentey2026binomial}.
The literature has also examined how replenishment
rules attenuate demand fluctuations at different
frequencies \parencite{dejonckheere2003measuring}
and how order smoothing improves supply chain
coordination \parencite{balakrishnan2004coordinating}.
These studies establish the importance of distinguishing
order variability from forecast uncertainty.
We further distinguish the inventory consequences of
changing the order spectrum from those of changing
replenishment timing at a given spectrum.
This distinction provides an economic basis for
jointly designing selective smoothing and replenishment
timing.

\subsection{Demand recovery and replenishment design}

A central question in the information-sharing literature
is whether orders can substitute for direct access
to customer demand.
Under order-up-to replenishment,
\textcite{lee2000value} show that sharing can lower
the manufacturer's cost when demand is serially
correlated, while \textcite{raghunathan2001informationa}
show that this benefit diminishes when the manufacturer
exploits the full order history.
\textcite{zhang2004evolution,gaur2005information}
characterize the time-series structure of orders under
ARMA demand and establish conditions under which
demand can be recovered from orders.
Subsequent work examines how demand recovery depends on
the number of supply chain stages and the information
available to upstream firms
\parencite{giloni2014forecasting,kovtun2019value}.
These studies primarily examine the information
available to the supplier under a given replenishment
policy.
In contrast, we examine whether preserving demand
recovery is desirable when the firms jointly optimize
replenishment.
Whereas \textcite{cui2015information} identify
information losses arising from deviations from
prescribed replenishment policies, we study information
losses that arise endogenously from coordinated
replenishment design.
Under strongly reversing demand, firms may deliberately
relinquish demand recovery to improve the alignment of
deliveries with customer demand.
We quantify the
operating benefit of relaxing this requirement.

\subsection{Demand dynamics and coordinated replenishment design}
The operating value of demand sharing depends on how
firms can respond to the information they receive.
Prior work examines this dependence through production
capacity, delivery lead times, order batch sizes,
collaborative forecasting, and decentralized decision
rights \parencite{gavirneni1999value,cachon2000supply,
aviv2001effect,caldentey2024managing}.
We build on the coordinated replenishment framework of
\textcite{caldentey2019inventory,caldentey2024information}
to investigate how demand dynamics shape optimal
replenishment design.   
We identify an operating benefit of replenishment timing
that is absent under i.i.d.\ demand
\parencite{caldentey2024information,talwai2026designing}.
When demand surprises affect customer demand across
multiple delivery dates, redistributing the replenishment
response across order periods can bring deliveries into
closer alignment with subsequent demand. 
We characterize when demand dynamics make such timing
beneficial, quantify the resulting inventory improvement,
and establish when the benefit persists after the firms
jointly optimize selective smoothing and timing.   
Methodologically, we extend the exact no-sharing
frontier analysis to MA(1) and the full stationary
AR(1) range.
Our proof works directly with arbitrary feasible
minimizing sequences, removing the square-summability
assumption on the Taylor coefficients of the log
outer factor imposed by
\textcite{caldentey2024information}.

\FloatBarrier

\section{Model and Operating Trade-offs}
\label{sec:econsetup-model}

\subsection{Demand, Replenishment, and Production}
We study a retailer that serves stationary Gaussian demand and replenishes from an upstream supplier. The economic benchmark follows \textcite{caldentey2024information}; our analysis examines how predictable demand dynamics change the replenishment responses supported by that benchmark. Customer demand is fully backlogged. Retailer orders are delivered in full after one period. Regular supplier production also takes one period, while immediate expediting covers any shortfall at an incremental cost. Figure~\ref{fig:supply-chain-structure} summarizes the physical flows and the two information regimes.
Demand and orders are causal linear processes with real, square-summable filters, driven by the same sequence
$(\epsilon_t)_{t\in\mathbb Z}$ of independent
$N(0,\sigma_\epsilon^2)$ demand innovations:
\begin{equation}
 D_t=d+\psi(L)\epsilon_t,\qquad
 O_t=d+\widetilde\psi(L)\epsilon_t.
 \label{eq:econsetup-processes}
\end{equation}
Here $L$ is the lag operator, $\psi(L)\epsilon_t=\sum_{j\geq0}\psi_j\epsilon_{t-j}$,
and similarly for $\widetilde\psi$. We assume demand is invertible:
each current or past demand innovation can be approximated with
arbitrarily small mean squared error by finite linear combinations of
current and past demand observations and a constant.
The demand filter is fixed and the retailer chooses the order filter.
We normalize $\psi(1)=1$. For a causal filter
$a(L)=\sum_{j\geq0}a_jL^j$, we write
$a(z)=\sum_{j\geq0}a_jz^j$ for the $z$-transform of its
coefficients, using $z$ as the lag variable. The series is
analytic for $|z|<1$. We call its boundary values
$a(e^{-i\omega})$, where they exist, the frequency
response.
The order $O_{t-1}$ placed in period $t-1$ arrives in the beginning of period $t$,
before the retailer faces demand $D_t$. Net inventory at the end
of period $t$ therefore satisfies
\begin{equation}
 I_t=I_{t-1}+O_{t-1}-D_t.
 \label{eq:inventory-material-flow}
\end{equation}
\begin{assumption}[Feasible Order Filters]
\label{ass:org_order_filter}
The policy class $\widetilde\Psi$ consists of real causal order filters
$\widetilde\psi$ with unit long-run response $\widetilde\psi(1)=1$,
finite order variance, and finite stationary variance of net inventory.
\end{assumption}
For each feasible filter $\widetilde\psi$, let
$\sigma_I(\widetilde\psi)$ denote the stationary standard deviation
of net inventory. The same policy class applies under both full
information and no sharing, and it allows noninvertible order filters.
Appendix~\ref{app:appendix-notation} gives the inventory filter
and the boundary convention at $z=1$.

\FloatBarrier

\subsection{Supplier Information and Operating Costs}
After observing period-$t$ orders, the supplier commits regular
production for the next period. Its information set is
$\mathcal F_t^{\mathrm{NS}}=\sigma(O_u:u\leq t)$ under NS and
$\mathcal F_t^{\mathrm{FI}}=\sigma(O_u,D_u:u\leq t)$ under FI.
The replenishment rule is known to the supplier in both regimes.
We measure the remaining uncertainty by the root mean squared
forecast error (RMSFE) of the next order,
\begin{equation}
 s_X(\widetilde\psi)
 =\left(\mathbb E\left[
 \left(O_{t+1}-\mathbb E[O_{t+1}\mid\mathcal F_t^X]\right)^2
 \right]\right)^{1/2},\qquad X\in\{\mathrm{FI},\mathrm{NS}\}.
 \label{eq:econsetup-rmsfe}
\end{equation}
The supplier uses its forecast of the retailer's next order to
decide how much stock to have ready. Let $h_S>0$ denote the
per-unit holding cost per period and $\Delta c>0$ the incremental
per-unit expediting cost relative to regular production.
Following \textcite{caldentey2024information}, the supplier
chooses a base-stock target $S_t$ after observing
$\mathcal F_t^X$ to minimize
\begin{equation}
 \mathbb E\left[
 h_S(S_t-O_{t+1})^+
 +\Delta c(O_{t+1}-S_t)^+
 \mid\mathcal F_t^X
 \right],
 \label{eq:supplier-target-problem}
\end{equation}
where $x^+=\max\{x,0\}$. We assume that the supplier can
reach its chosen target through the necessary upward or
downward stock adjustments. Under our stationary Gaussian model, the distribution of
net inventory and the conditional distribution of the next
order are Gaussian. The following proposition relates each
firm's optimized operating cost to the uncertainty it faces.
\begin{proposition}[Retailer and supplier operating costs]
\label{prop:supplier-forecast-cost}
Fix a feasible replenishment rule $\widetilde\psi$.
Let $h_R>0$ and $b_R>0$ denote the retailer's per-unit
holding and backlog costs, respectively.

\begin{enumerate}
    \item The retailer's optimal mean net inventory is
    $m_R^*=z_R\sigma_I(\widetilde\psi)$, and its expected
    operating cost per period is
    $C^R(\widetilde\psi)=K_I\sigma_I(\widetilde\psi)$,
    where $z_R=\Phi^{-1}(b_R/(h_R+b_R))$ and
    $K_I=(h_R+b_R)\phi(z_R)$.

    \item Under information regime
    $X\in\{\mathrm{FI},\mathrm{NS}\}$,
    the supplier's optimal base-stock target is
    $S_t^{X,*}=\mathbb E[O_{t+1}\mid\mathcal F_t^X]
    +z_Ss_X(\widetilde\psi)$, and its expected operating
    cost per period is
    $C_X^S(\widetilde\psi)=K_Ss_X(\widetilde\psi)$, 
    where $z_S=\Phi^{-1}(\Delta c/(h_S+\Delta c))$ and
    $K_S=(h_S+\Delta c)\phi(z_S)$.
\end{enumerate}
Here $\phi$ and $\Phi$ denote the standard normal density
and distribution function, respectively.
\end{proposition}
Retailer operating cost depends
on inventory variability, whereas supplier operating
cost depends on the uncertainty remaining after
forecasting orders.
The combined long-run average operating cost is therefore
\begin{equation}
 C_X(\widetilde\psi)
 =\underbrace{K_I\sigma_I(\widetilde\psi)}
 _{\text{retailer holding and backlog costs}}
 +\underbrace{K_Ss_X(\widetilde\psi)}
 _{\text{supplier holding and expediting costs}}.
 \label{eq:econsetup-policy-cost}
\end{equation}
The coefficients $K_I$ and $K_S$ convert inventory variability 
and forecast uncertainty into monetary costs per period.
Common regular production costs associated with unchanged
mean throughput are omitted.
A replenishment rule that minimizes retailer inventory
variability need not minimize combined operating cost. 
The firms may benefit from accepting greater retailer
inventory variability if the resulting improvement in order
forecast accuracy reduces supplier operating cost by more than
the increase in retailer inventory cost.
Moreover, the supplier's ability to anticipate future orders
depends on whether demand is shared. The firms therefore
coordinate replenishment to minimize combined operating
cost under each information regime.

For each information regime and each upper bound on the
supplier's next-order RMSFE, we characterize the lowest
retailer inventory standard deviation the firms can attain 
or approach.
\begin{definition}[Inventory--forecast-risk frontier]
\label{def:org_frontier}
For $X\in\{\mathrm{FI},\mathrm{NS}\}$ and allowance $\sigma\geq0$, let
\begin{equation}
 \Sigma_X(\sigma)
 =\inf_{\substack{\widetilde\psi\in\widetilde\Psi, \ s_X(\widetilde\psi)\leq\sigma}}
 \sigma_I(\widetilde\psi).
 \label{eq:econsetup-frontier}
\end{equation}
\end{definition}
The allowance is a design constraint, whereas a
policy is charged for its actual RMSFE. For unattained
frontiers, economic evaluation therefore uses actual
forecast risks along feasible minimizing sequences.
Economic selection over the frontier gives
\begin{equation}
 C_X^*(\kappa)
 =K_S\inf_{\sigma\geq0}
   \bigl\{\kappa\Sigma_X(\sigma)+\sigma\bigr\}.
 \label{eq:vois-weighted-cost}
\end{equation}
Equation~\eqref{eq:vois-weighted-cost} selects the forecast-risk allowance
that minimizes combined operating cost. The ratio $\kappa=K_I/K_S$
determines the preferred trade-off: a larger $\kappa$ makes retailer
inventory exposure relatively expensive, while a smaller $\kappa$
favors supplier forecastability. The scale $K_S$ converts the resulting
trade-off into monetary cost. Optimizing over allowances recovers the policy-cost infimum,
including when it is approached only along feasible sequences. 
To see what shapes these frontiers, we next examine how a replenishment rule affects both the alignment of deliveries with demand and the supplier’s ability to forecast orders.         
\subsection{Order Fluctuations, Replenishment Timing, and Demand Recovery}
\label{subsec:magnitude-phase-metrics}
\label{subsec:orders-demand-signal}
\label{sec:scm-model-rewritten} 
We return to the two replenishment rules in
Figure~\ref{fig:intro-anticipation-information} and apply them
to a repeating three-day demand cycle of $110$, $95$, and
$95$ units. Rule A, the demand-recovering rule, puts $80\%$ 
weight on today's demand and $20\%$ on yesterday's, generating
orders of $107$, $98$, and $95$ units. Rule B, the retailer-optimal
order-up-to rule in the reversing-demand example, reverses
these weights, generating orders of $98$, $107$, and $95$ units.
The two rules generate order fluctuations of the same
magnitude but place their largest orders on different days.
To distinguish these two properties, we index a demand cycle
of length $T$ by its angular frequency $\omega=2\pi/T$.
The replenishment rule’s frequency response at \(\omega\) is the value of its \(z\)-transform at \(z=e^{-i\omega}\).
At each frequency, the \emph{magnitude} of the replenishment
response measures how strongly demand fluctuations are
transmitted into orders, while its \emph{phase} describes
when order fluctuations occur relative to demand.
The two rules have the same magnitude response and dampen shorter demand cycles more strongly than longer ones. Both transmit about \(72\%\) of the amplitude of a three-day demand cycle and \(98\%\) of the amplitude of a twelve-day cycle. Their phases differ. Rule A responds more promptly to demand fluctuations, while Rule B shifts more of the response into the following day’s order. We use an inner–outer factorization to distinguish how strongly demand fluctuations pass through to orders from when those orders are placed.

Under Assumption~\ref{ass:org_order_filter}, 
the order \(z\)-transform \(\tilde\psi(z)\) belongs to the Hardy space \(H^2\), the space of analytic functions on the unit disk with
square-summable Taylor coefficients.
The canonical inner--outer factorization theorem
\parencite[Theorem~17.17]{rudin1987real} gives
\begin{equation}
 \tilde\psi(z)=Q(z)M(z),\qquad Q(0)>0,
 \label{eq:metrics-inner-outer}
\end{equation}
where $Q$ is outer and $M$ is inner.
The normalized outer factor is uniquely determined by
the magnitude of the order filter on the unit circle,
whereas the inner factor has
unit magnitude almost everywhere on the unit circle.
Writing $H=\tilde\psi/\psi$ for the replenishment
response to demand observations and $F=Q/\psi$ for
its demand-relative outer component, we have $H=FM$.
Consequently,  
\(
 |H(e^{-i\omega})|=|F(e^{-i\omega})|,
\) almost everywhere.
The outer factor determines how strongly demand
fluctuations are transmitted into orders and supplies
the baseline timing associated with that magnitude
response. The inner factor provides additional
replenishment timing without changing the order
spectrum.

At frequency $\omega$, the magnitude
$|F(e^{-i\omega})|$ determines how strongly orders respond
to customer demand fluctuations. A magnitude below one
indicates that order fluctuations are smaller than the
corresponding demand fluctuations at frequency $\omega$, while a magnitude above
one indicates amplification.
Selective smoothing shapes this response by dampening
certain demand cycles more than others. The resulting
\emph{order spectrum} describes how order variability is
distributed across frequencies. Denoting the demand
spectrum by $f_D(\omega)$, we obtain
\begin{equation}
\begin{aligned}
 f_O(\omega) =|F(e^{-i\omega})|^2f_D(\omega)=\frac{\sigma_\epsilon^2}{2\pi}
 |Q(e^{-i\omega})|^2,\quad 
 \operatorname{Var}(O_t) =\int_{-\pi}^{\pi}f_O(\omega)\,d\omega.
\end{aligned}
 \label{eq:metrics-order-spectrum}
\end{equation}
Order variance summarizes the overall size of order
fluctuations, whereas spectral smoothness measures describe
how that variation is distributed across frequencies.
Changing only the inner factor leaves the order spectrum
unchanged and therefore preserves both order variance
and spectral smoothness.
Order quantities can vary substantially across periods
while remaining easy for the supplier to forecast. Order
variance alone therefore does not
determine the supplier's forecasting burden.

The retailer's inventory absorbs the difference between
deliveries and customer demand. Let $z=e^{-i\omega}$.
At frequency $\omega$, a one-period delay multiplies the
response by $e^{-i\omega}$. Since orders arrive one period
after they are placed, the delivery response relative to demand
is $zH(z)$. The delay leaves the magnitude $|H(z)|$ unchanged
and shifts the phase by $-\omega$. For $H(z)\ne0$, define
the relative delivery phase as
\(
 \Delta(\omega)=\arg\!\bigl(zH(z)\bigr)
 \equiv \arg H(z)-\omega\pmod{2\pi}, \Delta(\omega)\in(-\pi,\pi],
\)
where $\arg$ denotes the principal argument. Angles that differ
by $2\pi$ describe the same position in the demand cycle, so
we represent each relative phase by its principal value.
The retailer's inventory variance is
\begin{equation}
 \sigma_I^2(\tilde\psi)
 =\sigma_\epsilon^2
 \left\|
 \frac{zQ(z)M(z)-\psi(z)}{1-z}
 \right\|_{H^2}^2.
 \label{eq:org_inventory_variance}
\end{equation}
Since $z\tilde\psi(z)=zH(z)\psi(z)$, the phase difference
between $z\tilde\psi(z)$ and $\psi(z)$ is $\Delta(\omega)$:
\begin{equation}
 \begin{aligned}
 |z\tilde\psi(z)-\psi(z)|^2
 ={}&|\tilde\psi(z)|^2+|\psi(z)|^2-2|\tilde\psi(z)||\psi(z)|\cos\Delta(\omega),
 \end{aligned}
 \label{eq:metrics-inventory-phase}
\end{equation} 
where $z=e^{-i\omega}$.
Consider one demand cycle and hold the amplitudes of the
demand and delivery fluctuations fixed. The cosine term then
shows how the timing of deliveries affects the mismatch.
When deliveries are in phase with demand ($\Delta(\omega)=0$),
above-average deliveries coincide with above-average demand,
and the fluctuations in the delivery--demand gap are smallest.
When deliveries are shifted by half a cycle
($\Delta(\omega)=\pi$), above-average deliveries coincide with
below-average demand, and the fluctuations in the gap are largest.
Inventory accumulates imbalances between deliveries and
demand over time. For a given mismatch amplitude,
longer cycles generate greater inventory variability
because these imbalances persist across more periods.
The denominator $1-z$ in \eqref{eq:org_inventory_variance}
captures this accumulation effect.

The retailer observes customer demand and uses that information
to place replenishment orders. The supplier observes the
resulting order history. We say a replenishment rule preserves
\emph{demand recovery} if the supplier can infer current
and past customer demand from the orders it has received.
Formally, demand recovery holds when each $D_{t-k}$,
$k\geq0$, belongs to the closed linear span of
$\{1,O_t,O_{t-1},\ldots\}$ in $L^2$.
Under the invertibility assumption on demand, this condition
is equivalent to recovering all current and past demand
innovations. In the inner--outer representation, demand
recovery holds exactly when $M\equiv1$.
The outer response therefore supplies the demand-recovering
replenishment rule at a given order spectrum.
A nonconstant inner factor changes replenishment timing
while giving up demand recovery.
Demand recovery is valuable for a given replenishment rule because
the supplier can plan production with the same forecast accuracy
using orders alone as with shared demand. 
Under FI, shared demand history reveals all demand innovations
through the current period. The only unpredictable component
of the next order is its response to the next demand innovation,
$Q(0)M(0)\epsilon_{t+1}$.
Under NS, some demand shocks that have already occurred can still
surprise the supplier when the next order arrives. To identify what
the supplier can predict from orders alone, write
$O_t-d=Q(L)\epsilon_t^w$, where
$\epsilon_t^w=M(L)\epsilon_t$.
Since $M$ has unit boundary magnitude, the normalized order
innovations $\epsilon_t^w$ are Gaussian white noise with
variance $\sigma_\epsilon^2$. Since $Q$ is outer, the supplier
can recover these innovations through $t$ from order history,
but they need not reveal the original demand innovations.
Its next-order forecast error is therefore
$Q(0)\epsilon_{t+1}^w$. This order innovation can contain
past demand shocks that shared demand history would have
revealed.
Thus
\begin{equation}
 s_{\mathrm{FI}}(\tilde\psi)=\sigma_\epsilon Q(0)|M(0)|,\qquad
 s_{\mathrm{NS}}(\tilde\psi)=\sigma_\epsilon Q(0).
 \label{eq:org_supplier_forecast_errors}
\end{equation}
The outer factor determines the supplier's forecast error
from order history alone. At a given order spectrum,
replenishment timing leaves this forecast error unchanged
but can decrease it under FI. Thus, the timing adjustment
determines how much additional forecasting accuracy the
supplier can obtain from sharing customer demand.

A Blaschke factor provides a way to change replenishment
timing without changing the order spectrum. For a real
zero $a$ inside the unit disk, the normalized Blaschke
factor is
\begin{equation}
 B_a(z)=\frac{z-a}{1-az},\qquad -1<a<1,
 \label{eq:signal-blaschke-factor}
\end{equation}
with $|B_a(e^{-i\omega})|=1$ and $B_a(1)=1$. 
Applying this factor to an outer replenishment rule changes
the distribution of its response across order periods
while preserving the magnitude response and the long-run
replenishment response. We refer to this adjustment as
Blaschke timing. The simplest example is $B_0(z)=z$, which delays the
entire replenishment response by one period.
In Figure~\ref{fig:intro-anticipation-information},
multiplying the demand-recovering outer rule by $B_{-1/4}$
produces the retailer's inventory-minimizing order-up-to
rule. This adjustment preserves the order spectrum and
the supplier's order-only forecast accuracy, but changes
retailer inventory variability and the forecasting benefit
from shared demand.
The factorization therefore separates two replenishment
design decisions. Selective smoothing changes which
demand fluctuations are transmitted into orders, whereas
Blaschke timing changes when the resulting orders are
placed. The following sections characterize how the firms
choose these adjustments to balance retailer inventory
costs and supplier forecast costs under different
information regimes.

\section{Two Motives for Replenishment Timing Under FI}
\label{subsec:fi-magnitude-phase}
\label{sec:org_iid_benchmark} 
  
Under full information, the supplier can use demand history
directly when planning production, even if orders no longer
reveal the full demand history. This allows the supply chain
to pursue two distinct motives for replenishment timing.
The first is \emph{delivery alignment}: retiming orders can
bring deliveries closer to when customers need them, thereby
reducing retailer inventory variability. The second is
\emph{forecast-driven deferral}: shifting part of the response
to a demand innovation into later orders gives the supplier
time to observe the innovation before committing production.
For a given replenishment rule $\tilde\psi=QM$,
equation~\eqref{eq:org_supplier_forecast_errors}
gives a forecast-error reduction of
$\sigma_\epsilon Q(0)(1-|M(0)|)$ from demand sharing.
Blaschke timing can therefore improve the supplier's forecast
under FI without changing the order spectrum or its
order-only forecast accuracy.
We use AR(1) and MA(1) demand to isolate the two motives
and then examine how they jointly determine optimal
replenishment timing.

\subsection{Delivery Alignment Under AR(1) Demand}
Because orders placed today arrive tomorrow, the retailer
accounts for anticipated demand at delivery when determining
today's replenishment. We use AR(1) demand to isolate this
inventory motive.
\begin{assumption}[AR(1) benchmark for demand anticipation]
\label{ass:org_ar1_demand}
Demand satisfies
\begin{equation}
 D_t-d=\rho(D_{t-1}-d)+(1-\rho)\epsilon_t,
 \qquad |\rho|<1,
 \label{eq:org_ar1_demand}
\end{equation}
with normalized demand $z$-transform
$\psi_\rho(z)=(1-\rho)/(1-\rho z)$.
\end{assumption}
The inventory-minimizing order-up-to rule replaces today's demand
and adjusts the order by the change in the retailer's
one-period-ahead demand forecast, $\rho(D_t-D_{t-1})$. After an
increase in demand, the retailer orders more than today's demand
if $\rho>0$, in anticipation of continued high demand, and less
if $\rho<0$, in anticipation of a reversal. The resulting rule
and its response to demand innovations are
\begin{equation}
 O_t-d=(1+\rho)(D_t-d)-\rho(D_{t-1}-d),\qquad
 \tilde\psi^{\mathrm{unc}}(z)
 =\psi_\rho(z)[(1+\rho)-\rho z].
 \label{eq:fi-ar1-unconstrained-timing}
\end{equation}
To isolate the inventory motive, fix $\sigma_\epsilon$ and use a
common FI forecast allowance $\sigma>\sigma_\epsilon$. The
immediate response to a demand innovation is
$\tilde\psi^{\mathrm{unc}}(0)=1-\rho^2$, so the supplier's FI
forecast error is $\sigma_\epsilon(1-\rho^2)<\sigma$ for every
$\rho$. The allowance therefore permits the retailer to choose
its order timing solely to minimize inventory variance. When $-1<\rho<0$, the
inventory-minimizing rule puts weight $1+\rho$ on today's demand and
$-\rho$ on yesterday's. As the expected reversal becomes stronger,
the retailer puts less weight on today's demand. Once $\rho<-1/2$,
the larger weight falls on yesterday's demand, and
$(1+\rho)-\rho z$ has a zero at $\alpha=(1+\rho)/\rho$ inside the unit disk.
Because the demand \(z\)-transform $\psi_\rho$ is outer, this
interior zero causes the rule to lose demand recovery. At
$\rho=-1/2$, the zero is at $-1$ and mean-square recovery still holds.

To isolate the effect of timing, compare the inventory-minimizing
rule with the rule obtained by swapping its two weights.
The swapped rule puts the larger weight on today's demand,
preserves demand recovery, and has the same magnitude at every
frequency. It gives the outer benchmark $Q_{\mathrm{refl}}$ below. The Blaschke
factor $B_\alpha$ takes this benchmark back to the inventory-minimizing
timing while preserving the order spectrum.
\begin{equation}
 \tilde\psi^{\mathrm{unc}}(z)
 =\underbrace{\psi_\rho(z)[-\rho+(1+\rho)z]}_{Q_{\mathrm{refl}}(z)}
 \underbrace{\frac{(1+\rho)-\rho z}{-\rho+(1+\rho)z}}_{B_\alpha(z)},
 \qquad -1<\rho<-\frac12.
 \label{eq:fi-ar1-unconstrained-factorization}
\end{equation}
Let $\sigma_u=(1-\rho)\sigma_\epsilon$ denote the standard deviation
of the one-period demand innovation. 
Applying $B_\alpha$ improves delivery alignment,
reducing retailer inventory variance by
$\sigma_u^2(1+2\rho)^2/(1-\rho^2)$ while preserving
the order spectrum and the supplier's order-only
forecast accuracy. Under the resulting rule, sharing
demand reduces the supplier's next-order RMSFE by
$-(1+2\rho)\sigma_u$.
Figure~\ref{fig:intro-anticipation-information}
illustrates this timing adjustment at $\rho=-0.8$.

\subsection{Forecast-Driven Deferral Under MA(1) Demand}
To isolate the forecast motive, we hold demand dynamics
fixed and vary the supplier's forecast allowance.
We use MA(1) demand because a demand innovation affects
demand only in the current and following periods
\parencites[Example~5.4]{caldentey2026binomial}.
\begin{assumption}[MA(1) benchmark for forecast pressure]
\label{ass:org_ma1_demand}
The demand $z$-transform is $\psi(z)=\psi_0+\psi_1z$,
where $\psi_0+\psi_1=1$ and $\psi_0\geq1/2$.
\end{assumption}
The condition $\psi_0\geq1/2$ ensures that demand history
reveals past and current innovations in the mean-square
sense. Under FI, the supplier can
therefore account for any part of the next order that responds
to an innovation it has already observed. Only the immediate
response to the next innovation contributes to forecast error.
Writing $s=\sigma/\sigma_\epsilon$, the forecast allowance
requires $|\tilde\psi_0|\leq s$. Without a binding allowance, the inventory-minimizing rule places
the full response to a demand innovation in the current order.
When $s<1$, that rule exceeds the supplier's forecast allowance.
The optimal rule uses the largest permitted immediate response
and shifts the remainder to the next order. 
\begin{proposition}[MA(1) FI response and frontier]
\label{prop:org_ma1_fi_frontier}
Under Assumptions~\ref{ass:org_order_filter} and
\ref{ass:org_ma1_demand}, the FI-optimal response is
$\tilde\psi_{\mathrm{FI}}^\star(z)=\alpha+(1-\alpha)z$,
where $\alpha=\min\{1,\sigma/\sigma_\epsilon\}$.
Its inventory frontier is
\begin{equation}
 \Sigma_{\mathrm{FI}}^2(\sigma)
 =\sigma_\epsilon^2\psi_0^2
 +[\sigma_\epsilon-\sigma]_+^2.
 \label{eq:org_ma1_fi_frontier}
\end{equation}
\end{proposition}
The first term is the inventory exposure to the contemporaneous
demand innovation, which an order for future delivery cannot
offset. The second term is the additional inventory variance
the supply chain incurs to meet the supplier's forecast
allowance. As the allowance tightens, the optimal rule shifts
more of its response to the next order. For $1/2\leq s<1$, the immediate
response remains at least as large as the deferred response,
and orders still reveal demand history. At $s=1/2$, the weights
are equal and the zero at $-1$ still permits mean-square recovery.
When $s<1/2$, meeting the allowance requires the optimal rule
to place more than half of its response in the next order.
The zero moves inside the unit disk, and the optimal rule
loses demand recovery.

To see what this additional deferral buys, compare the optimal
rule with the demand-recovering rule obtained by swapping its
two weights. The two rules have the same order spectrum.
The recoverable rule $Q_s$ places the larger weight on the
current innovation, and the Blaschke factor $B_s$ shifts that
weight to the next order:
\begin{equation}
 \tilde\psi_{\mathrm{FI}}^\star(z)
 =\underbrace{(1-s)+sz}_{Q_s(z)}
 \underbrace{\frac{s+(1-s)z}{(1-s)+sz}}_{B_s(z)},
 \qquad 0\leq s<\frac12.
 \label{eq:fi-ma1-factorization}
\end{equation}
Applying $B_s$ reduces the supplier's FI forecast
error by $(1-2s)\sigma_\epsilon$ while increasing
retailer inventory variance by
$(1-2s)\sigma_\epsilon^2$.
The firms accept this additional inventory exposure
to meet the supplier's forecast allowance.

\subsection{When Both Motives Shape the Same Rule}
The two motives can operate together under AR(1) demand.
The inventory-minimizing rule accounts for anticipated
demand at delivery, while a tighter supplier forecast
allowance requires additional deferral of the innovation
response.
\begin{proposition}[AR(1) FI response and frontier]
\label{prop:org_ar1_fi_frontier}
Under Assumptions~\ref{ass:org_order_filter} and
\ref{ass:org_ar1_demand}, let
$\Delta=[1-\rho^2-\sigma/\sigma_\epsilon]_+$.
The FI-optimal innovation response is
$\tilde\psi_{\mathrm{FI}}^\star(z)
=\psi_\rho(z)[(1+\rho)-\rho z]-\Delta(1-z)$.
Its inventory frontier is
\begin{equation}
 \Sigma_{\mathrm{FI}}^2(\sigma)
 =\sigma_\epsilon^2(1-\rho)^2
 +[\sigma_\epsilon(1-\rho^2)-\sigma]_+^2.
 \label{eq:org_ar1_fi_frontier}
\end{equation}
\end{proposition}
The adjustment $-\Delta(1-z)$ transfers part of the
innovation response from today's order to tomorrow's,
adding $\sigma_\epsilon^2\Delta^2$ to inventory variance.
Thus, the optimal rule combines inventory-driven demand
anticipation with forecast-driven deferral.
   
\section{Order Forecasting and Replenishment Timing Without Sharing}
\label{subsec:ma1-ar1-outer-comparison}

Under no sharing, the retailer still observes customer demand and
uses it to plan replenishment. The supplier must commit regular
production using order history alone. When can the firms retain
the replenishment rule they would choose under full information?

\subsection{When Order History Is Enough}
\label{subsec:ns-fi-response-feasibility}

When the FI-optimal rule preserves demand recovery, the supplier
forecasts equally well from order history alone, and the firms can
retain the same replenishment rule under NS. More generally, the
FI-optimal rule attains the FI inventory minimum under NS whenever
its order-only forecast error fits within the same allowance:
$\sigma_\epsilon Q_{\mathrm{FI}}(0)\leq\sigma$, where
$Q_{\mathrm{FI}}$ is its canonical outer factor. We first
characterize recovery at a given allowance and then determine
whether sharing reduces cost when the firms choose the allowance.

\begin{proposition}[Demand recovery and the value of sharing]
\label{prop:ma1-ns-recoverable}
\label{prop:vois-recovery-cutoffs}
Under Assumption~\ref{ass:org_order_filter}, the following hold.

\begin{enumerate}
\item[(i)] \emph{MA(1) at a given forecast allowance.}
Under Assumption~\ref{ass:org_ma1_demand}, the FI-optimal rule
preserves demand recovery exactly when
$\sigma\geq\sigma_\epsilon/2$. 

\item[(ii)] \emph{AR(1) at a given forecast allowance.}
Under Assumption~\ref{ass:org_ar1_demand}, the FI-optimal rule
preserves demand recovery exactly when $\rho\geq-1/2$ and
$\sigma\geq\sigma_\epsilon x_{\min}(\rho)$, where
$x_{\min}(\rho)=(1+\rho-2\rho^3)/[2(1+\rho)]$.
 
\item[(iii)] \emph{Optimized operating costs.}
In either benchmark, for finite $\kappa>0$, optimized FI and NS
costs coincide if and only if the FI cost-minimizing rule
preserves demand recovery. Sharing yields positive operating
savings for $\kappa$ below the applicable cutoff and zero savings
at or above it. The cutoffs are
\begin{equation}
 \kappa_{\mathrm{MA}}(\psi_0)=\sqrt{1+4\psi_0^2},
 \qquad
 \kappa_{\mathrm{AR}}(\rho)
 =
 \sqrt{1+\left(\frac{2(1+\rho)}{1+2\rho}\right)^2}
 \quad\text{for } -1/2<\rho<1.
 \label{eq:vois-cutoffs}
\end{equation}
For $-1<\rho\leq-1/2$, the AR(1) cutoff is infinite, so
sharing yields positive savings at every finite $\kappa>0$.
\end{enumerate}
At the recovery thresholds in (i) and (ii), boundary zeros
permit mean-square recovery. In each recoverable regime,
the FI rule also attains the NS frontier at the same allowance.
\end{proposition}

Appendix~\ref{app:fi-frontiers} gives the recovery thresholds
in (i) and (ii).
At $\rho=-1/2$, the inventory-minimizing order-up-to rule
preserves demand recovery, but the FI cost-minimizing rule
gives up recovery at every finite $\kappa$. Under stronger
reversals, even the order-up-to rule gives up recovery.
Once the allowance reaches $(-\rho)\sigma_u$, that rule is
feasible under NS and both regimes attain the same inventory
minimum. Sharing still lowers the supplier's forecast error
for that rule
(\cref{nsproof:thm:ar-high}). 
When the FI-optimal rule exceeds the supplier's
forecast allowance under NS,
\begin{equation}
 s_{\mathrm{FI}}
 =\sigma_\epsilon Q(0)|M(0)|
 \leq \sigma < \sigma_\epsilon Q(0)
 =s_{\mathrm{NS}},
 \label{eq:ns-redesign-condition}
\end{equation}
the firms must design replenishment to lower $Q(0)$.
Since retiming orders at a fixed spectrum leaves $Q(0)$
unchanged, improving the supplier's forecast requires
selective smoothing.
For an outer response $Q$,
\begin{equation}
 \log Q(0)
 =\frac{1}{2\pi}\int_{-\pi}^{\pi}
   \log|Q(e^{-i\omega})|\,d\omega.
 \label{eq:ns-geometric-mean}
\end{equation}
The forecast allowance places an upper
bound on the average log magnitude of the order response \eqref{eq:ns-geometric-mean}.
The firms can therefore achieve the same forecast accuracy
by moderately attenuating fluctuations across many
frequencies or sharply attenuating fluctuations around
a selected demand cycle.
We refer to the latter strategy as
\emph{concentrated attenuation} when a fixed amount of
additional log attenuation is placed in an increasingly
narrow band around a targeted cycle.
The design problem is to allocate this attenuation
across frequencies so as to minimize retailer inventory
variability.
   
\subsection{Improving Order Forecasts Through Concentrated Attenuation (MA(1))}
\label{subsec:singular-inner-policy-interpretation}
 
For MA(1) demand, Proposition~\ref{prop:ma1-ns-recoverable} solves
the no-sharing problem whenever $\sigma\geq\sigma_\epsilon/2$.
At the boundary $\sigma=\sigma_\epsilon/2$, the FI-optimal
rule $Q_\star(z)=(1+z)/2$ splits the response to a demand
innovation equally between today's and tomorrow's orders.
Because this rule preserves demand recovery, it also achieves the
lowest retailer inventory variance under NS at that allowance.
It therefore provides a benchmark for asking how much additional
inventory variance the firms must incur to improve the supplier's
forecast.
Write $s_{\mathrm{MA}}=\sigma/\sigma_\epsilon$. When
$0<s_{\mathrm{MA}}<1/2$, the FI-optimal rule
$s_{\mathrm{MA}}+(1-s_{\mathrm{MA}})z$ moves more than half of the
response into tomorrow's order. Shared demand lets the supplier
anticipate that deferred response. Its FI forecast error is
therefore $\sigma_\epsilon s_{\mathrm{MA}}=\sigma$.
From orders alone, the larger weight in the canonical outer
response gives forecast error $\sigma_\epsilon(1-s_{\mathrm{MA}})>\sigma$.
The FI-optimal rule thus exceeds the same allowance under NS,
as in \eqref{eq:ns-redesign-condition}.
Could a different split between the same two orders meet the
allowance? For a response $a+(1-a)z$, with $0\leq a\leq1$,
the canonical outer factor puts the larger weight first. The
supplier's NS forecast error is therefore
$\sigma_\epsilon\max\{a,1-a\}$, which reaches its minimum at equal
weights. A tighter allowance requires the firms to extend the
response beyond today's and tomorrow's orders.

At a fixed order spectrum, adding an inner factor leaves the
supplier's NS forecast error unchanged. Under MA(1) demand, it
increases retailer inventory variance by $\sigma_\epsilon^2M'(1)$,
which is strictly positive for any nonconstant admissible inner
factor. The firms can therefore restrict attention to
demand-recovering outer rules.
The identity follows from \eqref{nsproof:eq:iid-inner} and
Lemma~\ref{nsproof:lem:ma-shift}. 
Relative to $Q_\star$, meeting the tighter allowance requires
a reduction of $\gamma=-\log(2s_{\mathrm{MA}})$ in the average
log magnitude of the order response \eqref{eq:ns-geometric-mean}. 
The question is how to distribute that reduction across
frequencies. The two-period cycle is a natural candidate because
$Q_\star(-1)=0$. 
In the frequency response $Q_\star(e^{-i\omega})$,
the point $-1=e^{-i\pi}$ corresponds to $\omega=\pi$ .

Consider an outer adjustment $C$ to $Q_\star$. Require $C(1)=1$
to preserve the long-run replenishment response and
$C(0)=2s_{\mathrm{MA}}$ to meet the forecast allowance with equality,
since $Q_\star(0)=1/2$. Set $\gamma=-\log(2s_{\mathrm{MA}})>0$
and define $Q_r(z)=Q_\star(z)C_r(z)$ for $0<r<1$, where
\begin{equation}
\begin{aligned}
 C_r(z)
 =\exp\!\left\{-\gamma\frac{1-z}{1+rz}\right\}, \quad 
 -\log|C_r(e^{-i\omega})|
 =\gamma\frac{(1-r)(1-\cos\omega)}
 {1+r^2+2r\cos\omega}.
\end{aligned}
\label{eq:org_ma1_ns_filter}
\end{equation}
Each $C_r$ is outer and satisfies both requirements, so every
$Q_r$ gives the supplier the same NS forecast error $\sigma$.
The second equation measures log attenuation relative to $Q_\star$
at frequency $\omega$. Its average across frequencies is
$\gamma$ for every $r$. As $r\uparrow1$, attenuation vanishes
away from the alternating cycle and rises to $2\gamma/(1-r)$
at $\omega=\pi$. Thus $r$ controls how narrowly the same
average log attenuation is concentrated around that cycle.
For every admissible outer $Q$,
Lemmas~\ref{nsproof:lem:ma-shift} and~\ref{nsproof:lem:iid-outer}
give the variational bound
\[
 \frac{\sigma_I^2(Q)}{\sigma_\epsilon^2}
 \geq \psi_0^2+\frac14-\frac12\log\{2Q(0)\},
\]
with equality only at $Q_\star$. Under the tighter allowance
$Q(0)\leq s_{\mathrm{MA}}<1/2$, the bound implies an increase
in inventory variance of at least $\sigma_\epsilon^2\gamma/2$
relative to $Q_\star$. The policies $Q_r$ approach this lower
bound as $r\uparrow1$
(Appendix~\ref{sec:proof-ma1-ns-frontier}). The bound is
unattained because $Q_\star$ exceeds the forecast allowance.

\begin{proposition}[MA(1) NS frontier under a tight allowance]
\label{prop:org_ma1_ns_frontier}
Under Assumptions~\ref{ass:org_order_filter} and~\ref{ass:org_ma1_demand},
let $0<\sigma<\sigma_\epsilon/2$ and
$\gamma=-\log(2\sigma/\sigma_\epsilon)$.
The NS inventory frontier is
$\Sigma_{\mathrm{NS}}^2(\sigma)
=\sigma_\epsilon^2(\psi_0^2+1/4+\gamma/2)$.
This value is an unattained infimum approached by the outer
policies in \eqref{eq:org_ma1_ns_filter}.
\end{proposition}
The sequence $Q_r$ approaches the inventory bound, but its limit
does not satisfy the same forecast allowance. As $r\uparrow1$,
$C_r$ converges locally uniformly inside the unit disk to the
singular inner factor
\begin{equation}
 G_\gamma(z)=\exp\!\left\{-\gamma\frac{1-z}{1+z}\right\}.
 \label{eq:singular-policy-example}
\end{equation} 
The limiting rule $Q_\star G_\gamma$ has the same order
spectrum as $Q_\star$ but redistributes the replenishment
response across order dates.
For example, halving the supplier's NS forecast error
from $\sigma_\epsilon/2$ to $\sigma_\epsilon/4$
requires $\gamma=\log 2$.
Following a 100-unit demand innovation, $Q_\star$
adds 50 units to each of today's and tomorrow's orders,
whereas the feasible rule $Q_{0.99}$ increases the first
three orders by 25.0, 59.5, and 24.1 units and reduces
the fourth by 12.7 units.
Every feasible $Q_r$ preserves demand recovery and achieves
NS forecast error $\sigma_\epsilon/4$. Although the limiting
rule has nearly identical initial order responses to
$Q_{0.99}$, its canonical outer factor is $Q_\star$,
so its NS forecast error returns to $\sigma_\epsilon/2$.
Along the feasible sequence, the order spectrum converges
to that of $Q_\star$, while the increase in inventory
variance approaches its sharp lower bound
$\sigma_\epsilon^2G_\gamma'(1)
=(\log 2/2)\sigma_\epsilon^2$.

Under AR(1) demand, a shock can continue to affect demand beyond
the first delivery date. Retiming can then improve delivery
alignment and change which cycle the firms choose to attenuate.
 
\subsection{Choosing Attenuation and Timing Together (AR(1))}
\label{subsec:ar1-ns-joint-design}
\label{subsec:solution-regime-implications}
\label{sec:blaschke-help}

How long a demand surprise affects customer demand determines
which delivery dates matter for replenishment. Under MA(1), a
surprise today can affect demand through tomorrow, when the
order placed today first arrives (Assumption~\ref{ass:org_ma1_demand}).
Under AR(1), its effects can continue beyond that first delivery
\eqref{eq:org_ar1_demand}. With persistent demand
($\rho>0$), successive deviations tend to reinforce each other.
With reversing demand ($\rho<0$), a rise in demand can be followed
by a fall and then a rebound. The retailer can account for these
later movements by adjusting how it spreads replenishment across
order dates. The AR(1) example under FI showed how a Blaschke factor can
improve the alignment of deliveries with demand. Under NS, the
same adjustment leaves the order spectrum and the supplier's
forecast error unchanged. Whether it is worthwhile therefore
depends on its effect on retailer inventory. We first solve
this timing decision at a given spectrum, then ask whether the
gain survives when the firms can choose the spectrum as well.

For AR(1) demand, write $\sigma_I^2(F,M)$ for the retailer's
inventory variance in \eqref{eq:org_inventory_variance}
evaluated at $\tilde\psi=\psi_\rho FM$.
Fix $F$ with $\sigma_I^2(F,1)<\infty$. An inner factor with
infinite angular derivative at one gives infinite inventory
variance. The following result characterizes the best timing
adjustment at the fixed spectrum.

\begin{proposition}[Inventory improvement through Blaschke phase]
\label{prop:blaschke-help}
At a fixed relative outer response $F$, changing $M$ preserves
the order spectrum and the supplier's NS forecast error:
$|\tilde\psi(e^{i\theta})|^2
=|\psi_\rho(e^{i\theta})F(e^{i\theta})|^2$ a.e.\ and
$s_{\mathrm{NS}}=\sigma_\epsilon(1-\rho)F(0)$.
For an inner factor with finite angular derivative at one, the
change in inventory variance is
\begin{equation}
 \frac{\sigma_I^2(F,M)-\sigma_I^2(F,1)}{\sigma_\epsilon^2}
 =M'(1)-\frac{2\rho^2F(\rho)}{1-\rho^2}[1-M(\rho)].
 \label{eq:blaschke-cost-benefit}
\end{equation}
There exists an inner timing adjustment that strictly reduces inventory variance if and only if
\begin{equation}
 2|\rho|\sqrt{F(\rho)}>1+\rho.
 \label{eq:blaschke-activation} 
\end{equation}
The largest possible reduction is
\begin{equation}
 \sigma_I^2(F,1)-\min_M\sigma_I^2(F,M)
 =\sigma_\epsilon^2
 \frac{[2|\rho|\sqrt{F(\rho)}-(1+\rho)]_+^2}{1-\rho^2}.
 \label{eq:blaschke-gain}
\end{equation}
When the inequality holds, one real Blaschke factor minimizes
inventory variance. Otherwise, $M\equiv1$ is optimal.
\end{proposition}
The term \(M'(1)\) raises inventory variance. The term involving \(M(\rho)\) lowers it when retiming brings deliveries into closer alignment with demand.
Customer demand continues to draw down stock while the timing
of the deliveries that replenish it changes. The alignment
benefit captures how much of that exposure the retailer avoids
by bringing deliveries into closer alignment with later demand.
For example, after a demand increase followed by a reversal,
a delivery timed for the initial increase may arrive when
demand has already fallen. Redistributing the response can
reduce the inventory imbalance by shifting some replenishment
toward the subsequent rebound.
The size of this benefit depends on the outer response $F$.
The value $F(\rho)$ summarizes how the order weights in $F$
line up with the continuing effects of a demand surprise,
which decay geometrically and alternate in sign when $\rho<0$.
At a given $F$, condition \eqref{eq:blaschke-activation}
determines whether the alignment benefit is sufficient to
justify additional timing. When it is, a single real Blaschke
factor achieves the largest inventory-variance reduction.
Appendix~\ref{sec:outer-sequence-singular-measure} gives the optimizing
factor. The inventory benefits of Blaschke timing can be substantial.
For example, consider the sequence of outer responses
associated with the unrestricted NS solution at
$\rho=-0.9$ and $\kappa=1$.
Adding optimal Blaschke timing reduces retailer inventory
standard deviation by approximately $30.5\%$ in the limit,
without changing either the order spectrum or the supplier's
NS forecast error along the sequence
(Appendix~\ref{bwd-app:timing}).

The preceding comparison isolates the inventory benefit
of Blaschke timing at a given order spectrum.
We next examine whether this benefit persists when
the firms can optimize selective smoothing as well.
The firms must choose selective smoothing and Blaschke
timing jointly because the outer response affects both
the supplier's forecast accuracy and the inventory gains
available from additional timing.
Specifically, $F(0)$ determines the supplier's order-only
forecast error, whereas $F(\rho)$ governs the potential
inventory improvement from Blaschke timing through
\eqref{eq:blaschke-gain}.
An outer response that minimizes retailer inventory
variability while preserving demand recovery need not
remain optimal when additional timing is allowed.
To evaluate the benefit of allowing Blaschke timing,
we therefore optimize the outer response separately
with and without the demand-recovery requirement.
For $-1/2\leq\rho<1$, Theorem~\ref{thm:global} shows that
restricting the firms to recovery-preserving replenishment
leaves the optimized NS frontier unchanged.
Although additional timing may improve inventory performance
at a particular spectrum, the firms can attain or approach
equally good inventory performance by choosing a different
recovery-preserving response.
For $-1<\rho<-1/2$, allowing Blaschke timing can improve
the optimized NS frontier at some forecast allowances.
Whether it does depends on the joint choice of selective
smoothing and replenishment timing.

As in the MA(1) benchmark, the firms can improve the supplier's
forecast by concentrating additional attenuation around a
targeted demand cycle. The resulting outer response combines
a regular replenishment rule $P$ with an outer adjustment
$G_{\mu,r}$ that concentrates additional attenuation.
The firms therefore choose the regular replenishment weights,
the amount and location of concentrated attenuation, and any
additional Blaschke timing. As attenuation becomes increasingly
concentrated, $PG_{\mu,r}$ approaches $PG_\mu$, where the
singular inner factor $G_\mu$ describes the concentration limit.
\begin{proposition}[One cycle suffices for concentrated attenuation]
\label{prop:ar1-one-cycle-concentration}
In the compactified AR(1) NS problem, the firms can restrict
attention to concentration measures of the form
$\mu=(\gamma/2)(\delta_\theta+\delta_{-\theta})$, where
$\gamma\geq0$ and $0<\theta\leq\pi$, without increasing the minimum
inventory variance at a given forecast allowance.
\end{proposition}
Appendix~\ref{app:ar1-finite-characterization} incorporates this
reduction into the finite-dimensional frontier problem.
For a given $P$, the forecast error along the feasible outer
sequence approaches $e^{-\gamma}$ times the error under the
regular rule alone. The mass $\gamma$ therefore controls the
forecast improvement, and $\theta$ identifies the target cycle,
which has length $2\pi/\theta$ order intervals. The frequencies
$\pm\theta$ describe the same real cycle. At $\theta=\pi$,
they coincide at $z=-1$ and represent the two-period alternating
cycle. When $\gamma=0$, the choice of $\theta$ is immaterial.
 
Holding $P$ and $\gamma>0$ fixed lets the firms compare cycles
at the same forecast accuracy. By the AR(1) inventory identity
\eqref{nsproof:eq:ar-identity}, the regular rule $\psi_\rho P$
has normalized inventory variance $A_\rho(P)$. Applying the
identity to $\psi_\rho PG_\mu M$ adds the angular derivatives
$G_\mu'(1)+M'(1)$ and adjusts inventory variance for delivery
alignment. For a single target cycle,
$G_\mu'(1)=\gamma/(1-\cos\theta)$ and
$G_\mu(\rho)=e^{-u_\rho(\theta)}$. The limiting inventory
variance in units of $\sigma_\epsilon^2$ is therefore
\begin{equation}
\begin{aligned}
 \Phi_\rho(P,\gamma,\theta,M)
 &=
 A_\rho(P)+M'(1)+\frac{\gamma}{1-\cos\theta}
 -c_\rho P(\rho)\bigl[1-M(\rho)e^{-u_\rho(\theta)}\bigr],\\
 u_\rho(\theta)
 &=
 \gamma\frac{1-\rho^2}{1-2\rho\cos\theta+\rho^2},
 \qquad c_\rho=\frac{2\rho^2}{1-\rho^2}.
\end{aligned}
\label{eq:ar1-cycle-inventory}
\end{equation}
For fixed $P$, $\gamma$, and $M$, the target cycle changes
two terms in \eqref{eq:ar1-cycle-inventory}. The direct inventory
exposure $\gamma/(1-\cos\theta)$ is lowest at the alternating
cycle. Moving to a three-period cycle, for example, raises
this contribution from $\gamma/2$ to $2\gamma/3$. A longer
cycle is worthwhile if the gain in delivery alignment offsets
this increase.
Because longer cycles correspond to smaller $\theta$, the
marginal comparison follows from
\begin{equation}
 \frac{\partial\Phi_\rho}{\partial\theta}
 =
 \gamma\sin\theta
 \left[
 -\frac{1}{(1-\cos\theta)^2}
 +\frac{2\rho(1-\rho^2)c_\rho P(\rho)M(\rho)
         e^{-u_\rho(\theta)}}
        {(1-2\rho\cos\theta+\rho^2)^2}
 \right].
\label{eq:ar1-cycle-inventory-derivative}
\end{equation}
Under strong demand reversal, $\rho<-1/2$ and $P(\rho)>0$.
If $M(\rho)\geq0$, the bracket is negative, so inventory
variance falls as $\theta$ approaches $\pi$. If $M(\rho)<0$,
the delivery-alignment term makes a positive contribution to
the bracket. A positive bracket at $\theta=\pi$ then means
that targeting a slightly longer cycle lowers inventory
variance. At an interior optimum, the bracket vanishes because
the marginal gain from delivery alignment exactly offsets the
marginal increase in direct inventory exposure.

In the MA(1) benchmark, the equal-weight rule
$Q_\star(z)=(1+z)/2$ already cancels the two-period alternating
cycle because $Q_\star(-1)=0$. Concentrating attenuation around
that cycle further improves the supplier's order-only forecast,
and the resulting sequence approaches the inventory lower bound.
Under AR(1), the firms can choose the regular order weights
along with the target cycle. By Lemma~\ref{lem:ma2}, the regular
rule uses current demand and at most two lags, with demand-relative
response $P_{a,b}(z)=a+(1-a-b)z+bz^2$ and innovation response
$Q_{\mathrm{reg}}(z)=\psi_\rho(z)P_{a,b}(z)$.
At an optimum with positive concentration, the normalized
forecast allowance $s=\sigma/\sigma_u$ binds, giving
$ae^{-\gamma}=s$ and hence $\gamma=\log(a/s)$.
A larger weight on current demand therefore requires more
concentrated attenuation to meet the same forecast allowance.
Equation~\eqref{eq:ar1-cycle-inventory-derivative} further
links the regular weights to the choice of target cycle
through $\gamma$ and $P(\rho)$.

\begin{proposition}[The regular replenishment rule keeps the targeted demand cycle out of orders]
\label{prop:ar1-singular-support-outer-root-matching}
Let $F^\star=P_{a,b}G_\mu$ be the limiting relative outer response
at a global minimizer of the compactified AR(1) NS problem.
If $\mu(\mathbb T)>0$, the unit-circle zeros of $P_{a,b}$
are exactly the points corresponding to the frequencies in
the support of $\mu$: 
\begin{equation}
 \{z\in\mathbb T:P_{a,b}(z)=0\}
 =\{e^{iu}:u\in\operatorname{supp}(\mu)\}.
 \label{eq:ar1-singular-support-outer-root-matching}
\end{equation}
\end{proposition}

For an interior target $0<\theta<\pi$ with positive
concentration, the optimality conditions give $b=a$.
Along this boundary, the firms adjust both regular weights
together while maintaining the binding forecast allowance
$\gamma=\log(a/s)$.
Holding the target cycle and timing factor fixed, the
corresponding weight condition is
\[
 \frac{d}{da}\Phi_\rho
 \bigl(P_{a,a},\log(a/s),\theta,M\bigr)
 =
 \partial_a\Phi_\rho+\partial_b\Phi_\rho
 +\frac{1}{a}\partial_\gamma\Phi_\rho=0.
\]
Combining the weight and cycle optimality conditions
yields $2a(1-\cos\theta)=1$, so
$P_{a,a}(z)=a(1-e^{i\theta}z)(1-e^{-i\theta}z)$.
For a three-period target ($\theta=2\pi/3$),
$a=b=1/3$, and the regular rule cancels that cycle
by averaging three successive demand observations.
For the two-period alternating cycle ($\theta=\pi$),
the optimal weights satisfy $a+b=1/2$, giving
$P_{a,b}(-1)=0$.
The regular weights thus cancel the targeted cycle,
while concentrating attenuation around that cycle
further improves the supplier's order-only forecast.
Additional Blaschke timing can improve delivery alignment
without changing forecast accuracy.
The following theorem characterizes the resulting NS
frontier over the full stationary AR(1) range.
\begin{theorem}[AR(1) NS frontier]
\label{thm:ar1-ns-frontier}
Consider stationary AR(1) demand with $-1<\rho<1$ and a positive
supplier forecast allowance $\sigma$.

\begin{enumerate}
\item For $-1/2\leq\rho<1$, preserving demand recovery leaves the
NS frontier unchanged. The transition allowance is the recovery
threshold from Proposition~\ref{prop:ma1-ns-recoverable},
$\sigma_{\mathrm{tr}}(\rho)=\sigma_\epsilon x_{\min}(\rho)$.
Below this threshold, the frontier is an unattained infimum
approached by feasible recovery-preserving rules that concentrate
attenuation around the two-period alternating cycle ($\theta=\pi$).
At and above the threshold, the recoverable FI rule attains the
NS frontier, so
$\Sigma_{\mathrm{NS}}^2(\sigma)=\Sigma_{\mathrm{FI}}^2(\sigma)$.
The exact frontier below the transition is given in
\cref{thm:global}.

\item For $-1<\rho<-1/2$, let $s=\sigma/\sigma_u$. Write
$V_-(\rho,s)$, $V_{\mathrm{pair}}(\rho,s)$, and $V_0(\rho,s)$
for the optimized normalized inventory variances of the
alternating-cycle, intermediate-cycle, and no-concentration
families, respectively. Each family optimizes its regular order
weights and any Blaschke timing adjustment at the given allowance.
The NS frontier is
\[
 \frac{\Sigma_{\mathrm{NS}}^2(\sigma)}{\sigma_\epsilon^2}
 =\min\{V_-(\rho,s),\,V_{\mathrm{pair}}(\rho,s),\,V_0(\rho,s)\}.
\]
The family values are given in \cref{sncheck:thm:main}.
The frontier is attained exactly when
$V_0(\rho,s)\leq\min\{V_-(\rho,s),\,V_{\mathrm{pair}}(\rho,s)\}$,
including ties. Otherwise, the frontier is an unattained infimum
approached by feasible rules that concentrate attenuation in an
increasingly narrow band around the target cycle.
See Appendix~\ref{sec:outer-sequence-singular-measure}.
\end{enumerate}
\end{theorem}
 
\begin{figure}[!htbp]
 \centering
 \captionsetup{font=small,labelfont=bf,justification=raggedright,
  singlelinecheck=false,width=0.96\linewidth,skip=6pt}
 \includegraphics[width=0.96\linewidth]{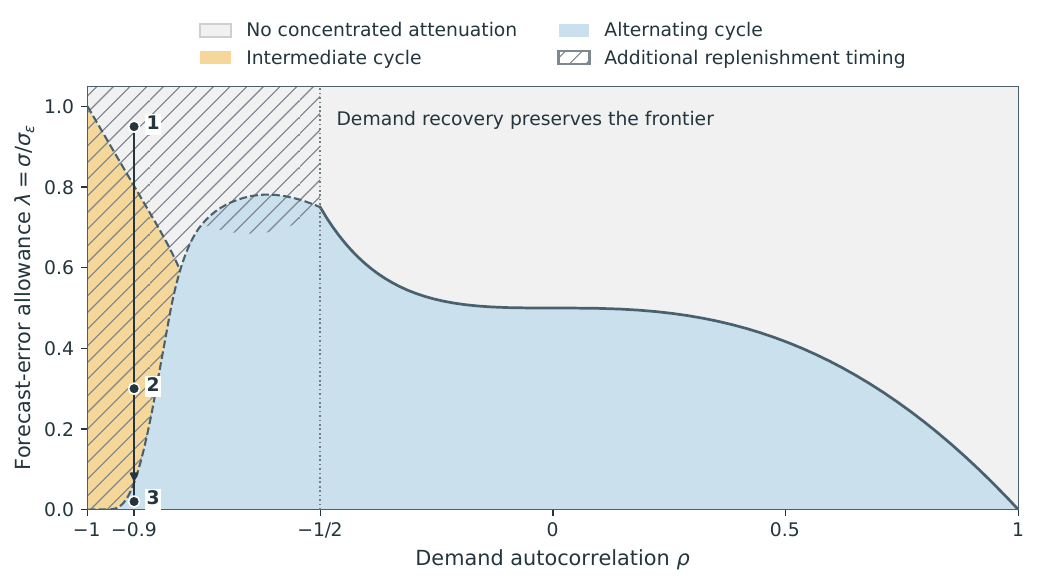}
\caption{\textbf{Optimal replenishment design under NS.}
Fills identify the selected attenuation family at forecast
allowance $\lambda=\sigma/\sigma_\epsilon$.
Hatching indicates an inventory benefit from additional
Blaschke timing at unchanged order-only forecast accuracy.
The cycle regions represent unattained frontiers approached
by concentrated attenuation.
The solid boundary is analytical, while dashed boundaries
are numerical
(Appendix~\ref{app:ar1-map-status}).
Numbered points illustrate progressively tighter allowances
at $\rho=-0.9$.}
 \label{fig:ar1-no-sharing-regimes}
\end{figure}
Figure~\ref{fig:ar1-no-sharing-regimes} illustrates
the joint choice of concentrated attenuation and
Blaschke timing. The fill identifies the selected
attenuation family, while the hatching indicates
whether additional Blaschke timing improves
inventory performance.
At $\rho=-0.9$, progressively tighter forecast
allowances lead to distinct replenishment designs.
At $\lambda=0.95$, the firms use Blaschke timing
without concentrated attenuation.
At $\lambda=0.30$, they combine Blaschke timing
with concentrated attenuation around an
intermediate cycle.
At $\lambda=0.02$, attenuation concentrates around
the alternating cycle without additional timing.
Thus, even under the same demand dynamics,
the required forecast accuracy determines both
which cycle is worth targeting and whether giving
up demand recovery improves inventory performance.       
\section{The Operating Value of Demand Sharing and Replenishment Design}
\label{subsec:vois-results}
We evaluate the operating value of demand sharing by
optimizing replenishment separately under each information
regime. For a given cost ratio $\kappa=K_I/K_S$, let
$C_{\mathrm{NS}}^*(\kappa)$ and
$C_{\mathrm{FI}}^*(\kappa)$ denote the optimized operating
costs under NS and FI, respectively, as defined in
\eqref{eq:vois-weighted-cost}.
We distinguish the savings available from optimizing
replenishment without sharing from the additional
savings available from sharing demand and reoptimizing
the replenishment rule.
\providecommand{\VoIS}{\operatorname{VoIS}}
\label{sec:econsetup-vois-selection}
We measure the absolute operating savings from demand sharing
by $\Delta C(\kappa)=C_{\mathrm{NS}}^*(\kappa)
-C_{\mathrm{FI}}^*(\kappa)\geq0$.
The saving fraction $S(\kappa)=\Delta C(\kappa)/C_{\mathrm{NS}}^*(\kappa)$
is the fraction of optimized NS cost eliminated by sharing,
while $\VoIS(\kappa)=\Delta C(\kappa)/C_{\mathrm{FI}}^*(\kappa)$
is the NS cost premium relative to optimized FI cost,
as in \textcite{caldentey2024information}.
The two relative measures satisfy $S=\VoIS/(1+\VoIS)$.
Appendix~\ref{sec:vois-calculations} gives the
optimizer formulas.

\subsection{Magnitude of the Operating Benefits of Sharing}
\label{sec:vois-predictability-magnitude}

\begin{figure}[!htbp]
 \centering
 \captionsetup{font=small,labelfont=bf,justification=raggedright,
  singlelinecheck=false,width=0.96\linewidth,skip=6pt}
 \includegraphics[width=0.96\linewidth]{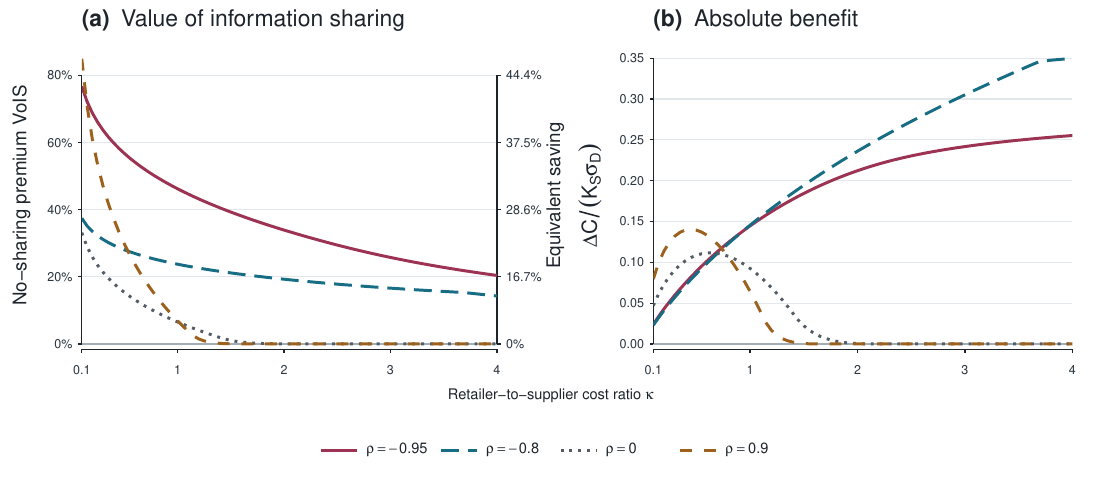}
\caption{\textbf{Relative and absolute operating savings
from demand sharing.}
Demand autocorrelations are $\rho=-0.95,-0.8,0,0.9$.
Panel (a) reports the NS cost premium $\VoIS$ and
equivalent saving fraction $S=\VoIS/(1+\VoIS)$.
Panel (b) reports absolute savings in units of
$K_S\sigma_D$, holding both $K_S$ and $\sigma_D$ fixed.
Unattained values are cost infima.}
 \label{fig:vois-demand-direction-selected}
 \label{fig:ar1-vois-full-range}
\end{figure}

The cost ratio $\kappa$ distinguishes supplier-dominated
operating environments, where forecast errors are relatively
expensive, from retailer-dominated environments, where
inventory variability is relatively expensive.
Figure~\ref{fig:vois-demand-direction-selected} compares
relative and absolute savings under strong demand
reversals, independent demand, and persistent demand.
For the absolute comparison, we hold $K_S$ and the demand
standard deviation $\sigma_D$ fixed while varying
$K_I=\kappa K_S$.
When supplier forecast errors dominate operating costs,
the firms can benefit substantially from demand sharing.
With shared demand, the retailer can defer its response
to an innovation until the supplier has observed it.
For sufficiently small $\kappa$, this eliminates the
supplier's forecast error altogether. Without sharing,
zero forecast error is unattainable and approaching it
requires increasingly concentrated attenuation.
This difference generates large relative savings in
panel~(a). However, with $K_S$ fixed, both optimized
operating costs approach zero as $\kappa\downarrow0$.
The absolute savings in panel~(b) therefore become small,
despite the large percentage savings.

As retailer inventory costs increase, improving the
supplier's forecast through selective smoothing becomes
more costly. Demand sharing can then generate substantial
absolute savings by improving forecast accuracy without
requiring the same inventory burden.
For independent and persistent demand ($\rho=0$ and
$\rho=0.9$), sufficiently large cost ratios favor
demand-recovering replenishment rules, eliminating the
operating benefit of sharing. Under strong demand
reversal, however, the inventory-minimizing rule itself
gives up demand recovery, allowing sharing to remain
valuable even when inventory costs dominate.
Under strong demand reversal, both information regimes
approach the same inventory-minimizing order-up-to rule
as $\kappa\to\infty$. However, the supplier's forecast
errors under that rule differ: $(1+\rho)\sigma_u$ under
FI and $(-\rho)\sigma_u$ under NS.
Proposition~\ref{prop:vois-ou-strict-improvement} and
\eqref{eq:fi-cost} therefore imply
\begin{equation}
 \lim_{\kappa\to\infty}
 \frac{\Delta C(\kappa)}{K_S\sigma_D}
 =(-1-2\rho)\sqrt{1-\rho^2},
 \qquad -1<\rho<-1/2.
 \label{eq:vois-strong-reversal-absolute-limit}
\end{equation}
Thus, demand sharing continues to generate positive
absolute operating savings even as its contribution
to total operating cost becomes small.
Relative savings measure the importance of demand sharing
within the supply chain's operating cost structure,
whereas absolute savings quantify the operating surplus
available to cover the costs of sharing demand.

\subsection{Operating Benefits of Replenishment Optimization}
\label{sec:vois-alternating-store-groups}
\begin{figure}[!htbp]
 \centering
 \captionsetup{font=small,labelfont=bf,justification=raggedright,
  singlelinecheck=false,width=0.96\linewidth,skip=6pt}
 \includegraphics[width=0.98\linewidth]{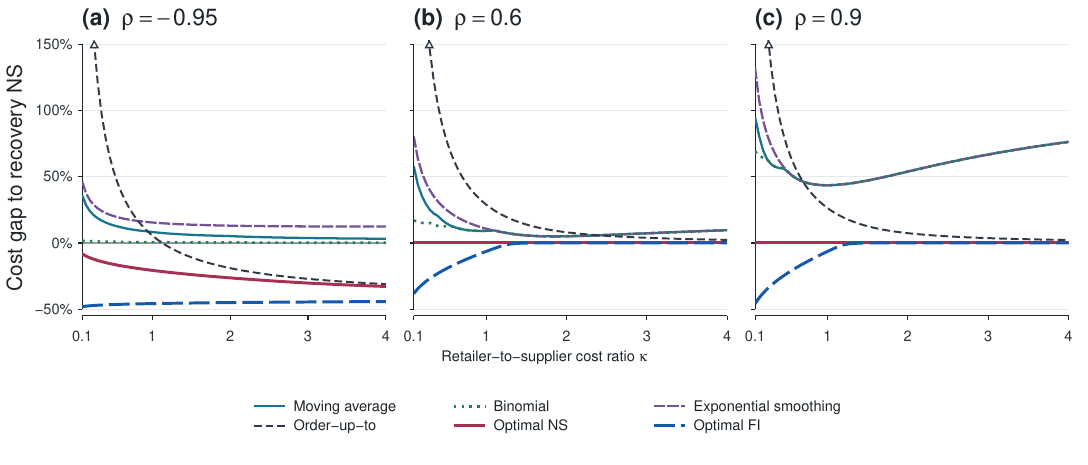}
\caption{\textbf{Operating costs of practical and
optimized replenishment rules.}
Panels (a)--(c) correspond to $\rho=-0.95,0.6,0.9$.
Costs are reported as $100(C/C_{\mathrm{rec}}^*-1)$,
relative to optimal NS with demand recovery (zero line).
Order-up-to and optimally tuned smoothing rules are
evaluated under NS. The red and blue curves represent
unrestricted optimal NS and optimal FI, respectively.
Unattained values are cost infima.}
 \label{fig:vois-practical-costs}
\end{figure}

Firms need not share demand to improve their operating
performance. We distinguish the benefits of optimizing
selective smoothing while preserving demand recovery,
allowing additional Blaschke timing, and sharing demand.
Write $c_\kappa=\kappa\sigma_I+s_{\mathrm{NS}}$
for operating cost under NS in units of $K_S$.
Let $c_{\mathrm{rec}}^*(\kappa)$ and
$c_{\mathrm{NS}}^*(\kappa)$ denote its infima with
and without the demand-recovery requirement,
respectively, and let
$C_{\mathrm{rec}}^*=K_Sc_{\mathrm{rec}}^*(\kappa)$.
\begin{proposition}[Optimal replenishment with demand recovery]
\label{prop:vois-recovery-lower-bound}
For any class of admissible demand-recovering replenishment
rules, the recovery-preserving NS frontier provides a
lower bound on inventory standard deviation at each
supplier forecast allowance, and
$c_{\mathrm{rec}}^*(\kappa)$ provides a lower bound on
operating cost for every $\kappa>0$.

For stationary AR(1) demand, the recovery-preserving
benchmark is attained or approached by demand-recovering rules
with response
$H_{\mathrm{rec},r}(z)=P_{a,b}(z)\exp\{-\gamma(1-z)/(1+rz)\}$.
When $\gamma>0$, these rules approach the benchmark
by concentrating attenuation around the two-period
alternating cycle as $r\uparrow1$.
When $\gamma=0$, the regular rule itself attains
the benchmark.
\end{proposition}
Appendix~\ref{sec:vois-recovery-benchmark} gives the
parameter restrictions and optimization.
The recovery-preserving benchmark characterizes the best
performance available through selective smoothing without
giving up demand recovery. 
Allowing Blaschke timing enlarges the policy class. Its
operating benefit is measured after the firms reoptimize
the outer response as well as timing. Order-up-to, in
contrast, minimizes retailer inventory cost alone.
\begin{proposition}[Cost improvement over order-up-to under NS]
\label{prop:vois-ou-strict-improvement}
For stationary AR(1) demand with fixed $\rho\in(-1,1)$,
let $c_{\mathrm{OU}}(\kappa)$ denote the operating
cost of order-up-to under NS. Then
\[
 c_{\mathrm{NS}}^*(\kappa)<c_{\mathrm{OU}}(\kappa)
 \quad\text{for every finite }\kappa>0,
 \qquad
 \lim_{\kappa\to\infty}
 [c_{\mathrm{OU}}(\kappa)-c_{\mathrm{NS}}^*(\kappa)]
 =0.
\]
Both comparisons apply when the NS cost infimum
is approached by a sequence of feasible rules.
\end{proposition}
Because order-up-to already minimizes retailer inventory
variability, a small departure from this rule incurs
only a second-order inventory cost increase but can
generate a first-order reduction in supplier forecasting
cost. Coordinated replenishment therefore yields a
strict operating improvement at every finite cost ratio.
Figure~\ref{fig:vois-practical-costs} compares
the practical rules with the three optimized benchmarks.
The vertical axis expresses every cost relative to optimal
NS with demand recovery, so that the zero line provides
a common reference across the comparisons.

The equal-weight moving-average, binomial, and exponential
smoothing rules preserve demand recovery. Each rule's window
length or smoothing parameter is selected to minimize
operating cost at each $\kappa$. Even after this tuning,
their costs cannot fall below the recovery-preserving
benchmark $C_{\mathrm{rec}}^*$. The gap from each practical
rule to the zero line measures the opportunity to improve
its selective smoothing response while retaining demand
recovery. This bound applies to any admissible
demand-recovering family, not only the three examples.

The gap between the zero line and the red curve measures the operating gain from allowing Blaschke timing under NS. Each benchmark chooses its own order spectrum.
Under strong demand reversal ($\rho=-0.95$), Blaschke timing
becomes increasingly valuable as retailer inventory costs
dominate. The inventory-minimizing order-up-to rule assigns
weights $0.05$ and $0.95$ to today's and yesterday's demand,
respectively, and gives up demand recovery.
Recovery-preserving rules face a strictly positive inventory gap
\eqref{eq:vois-recovery-inventory-gap}. Consequently, restricting the firms to selective
smoothing alone becomes increasingly costly, and even
order-up-to can outperform the optimized recovery-preserving
benchmark at sufficiently large $\kappa$.
In contrast to panel (a), allowing Blaschke timing generates
no additional operating savings under NS in panels (b) and 
(c), as established in \cref{thm:ar1-ns-frontier}.
Nevertheless, conventional smoothing rules remain substantially
more costly than optimized NS.
As $\kappa$ increases, aligning deliveries with anticipated
demand becomes increasingly important. Conventional smoothing
rules use nonnegative weights on current and past demand.
Under persistent demand, however, the inventory-minimizing
rule places a weight greater than one on current demand
and a negative weight on previous demand, allowing the
retailer to anticipate the continuation of demand changes. For example,
at $\rho=0.9$, order-up-to has weights $1.9$ and $-0.9$
on today's and yesterday's demand, respectively. The practical
smoothing families cannot reproduce these weights by tuning
their parameters.

The distance between the red and blue curves is the
absolute value of demand sharing, expressed relative to
the common recovery-preserving benchmark.
In panels (b) and (c), the optimized NS and FI curves
merge at the analytical sharing cutoffs:
$\kappa_{\mathrm{AR}}(0.6)\approx1.77$ and
$\kappa_{\mathrm{AR}}(0.9)\approx1.69$.
Beyond these points the preferred replenishment rule
preserves demand recovery, so shared demand creates no
further operating savings. Nevertheless, the practical
rules can remain substantially more costly than optimized
NS. Demand sharing can have zero operating value while
replenishment redesign still offers substantial gains.
As a separate numerical illustration, at $\rho=-0.9$
and $\kappa=1$, redesigning replenishment without sharing
saves $25.3\%$ of order-up-to operating cost. Sharing demand
and reoptimizing saves a further $29.2\%$ of optimized NS
cost. At $\kappa=4$ in the same demand environment, the
corresponding savings are $2.6\%$ and $15.7\%$. 
Together, the benchmarks distinguish the operating gains
from optimizing selective smoothing, allowing additional
Blaschke timing, and sharing demand.

\FloatBarrier

\renewcommand*{\bibfont}{\normalfont\normalsize}
\printbibliography

\newpage
\appendix %
\etocdepthtag{appendix}
\begin{center}
    \LARGE\textbf{Online Appendix}
\end{center}
\vspace{1em}  

\begingroup
\small
\renewcommand{\contentsname}{Appendix Contents}
\etocsetnexttocdepth{subsection}
\etocsettagdepth{main}{none}
\etocsettagdepth{appendix}{section}
\etocsettagdepth{appendix-with-subsections}{subsection}
\tableofcontents
\endgroup
\clearpage

\setcounter{secnumdepth}{4}
\etocdepthtag{appendix-with-subsections}
\section{Supplementary Theoretical Results}
\label{app:supplementary-results}
The formulas below give the exact frontiers, the replenishment rules
that implement or approach them, and the resulting operating costs.

\subsection{Notation and Model Identities}
\label{app:appendix-notation}

The demand and complete order filters $\psi$ and $\tilde\psi$ use
the normalization in \eqref{eq:econsetup-processes}. In the
canonical factorization \eqref{eq:metrics-inner-outer},
$\tilde\psi=QM=\psi FM$, where $Q$ is the complete outer response,
$F=Q/\psi$ is the demand-relative outer response, and $M$ is inner.
The inventory filter is $\phi_I(z)=(z\tilde\psi(z)-\psi(z))/(1-z)$.
Equation~\eqref{eq:org_inventory_variance} gives its variance in
innovation units, and \eqref{eq:org_supplier_forecast_errors}
gives the FI and NS forecast errors.
Orders recover demand in mean square exactly when $M\equiv1$.
The normalization $\tilde\psi(1)=1$ denotes the ordinary
coefficient sum and agrees with the radial limit.

For MA(1) write $p=\psi_0$ and measure the allowance by
$s=\sigma/\sigma_\epsilon$. For AR(1) use $\psi_\rho(z)=(1-\rho)/(1-\rho z)$,
$\sigma_u=(1-\rho)\sigma_\epsilon$, and $s=\sigma/\sigma_u$.
Inventory variances in the AR(1) frontier formulas are
normalized by $\sigma_\epsilon^2$.
Set $k=(1-\rho)/(1+\rho)$ and $c=2\rho^2/(1-\rho^2)$, and define
\[
 A_\rho(H)=\left\|\frac{z\psi_\rho H-\psi_\rho}{1-z}\right\|_{H^2}^2,
 \qquad
 h_\rho(y)=\frac{[2|\rho|\sqrt y-(1+\rho)]_+^2}{1-\rho^2},\quad y\geq0.
\]
Here $h_\rho$ is the normalized inventory improvement from optimal
Blaschke timing at point evaluation $y$.

For a normalized relative outer response $F$ and a normalized
inner factor $M$ with finite angular derivative at one,
\eqref{eq:blaschke-cost-benefit} gives the inventory identity
\begin{equation}\label{nsproof:eq:ar-identity}
 \left\|\frac{z\psi_\rho FM-\psi_\rho}{1-z}\right\|_{H^2}^2
 =
 A_\rho(F)+M'(1)
 -\frac{2\rho^2F(\rho)}{1-\rho^2}\{1-M(\rho)\}.
\end{equation}
Optimizing timing by \Cref{prop:blaschke-help} gives
\begin{equation}
 \frac{\Sigma_{\mathrm{NS},\rho}^2(\sigma)}{\sigma_\epsilon^2}
 =\inf_{F\in\mathcal O_s}J_\rho(F),\qquad
 J_\rho(H)=A_\rho(H)-h_\rho(H(\rho)).
 \label{eq:exact-outer}
\end{equation}
Here $\mathcal O_s$ consists of real outer $F$ with $F(1)=1$,
$0<F(0)\leq s$, and $A_\rho(F)<\infty$.

\subsubsection{Singular factors and concentration kernels}
For a finite positive measure $\mu$ on the unit circle $\mathbb T$
singular with respect to arc length, define
\begin{equation}
 G_\mu(z)=\exp\left\{-\int_{\mathbb T}
                      \frac{\zeta+z}{\zeta-z}\,d\mu(\zeta)\right\},
 \qquad |z|<1.
 \label{eq:design-singular-inner-definition}
\end{equation}
The factor has unit boundary magnitude almost everywhere and
$G_\mu(0)=e^{-\gamma}$, where $\gamma=\mu(\mathbb T)$.
A real singular factor uses a conjugation-symmetric measure.
For total mass $\gamma$ split equally between $e^{i\theta}$
and $e^{-i\theta}$ at $0<\theta\leq\pi$,
\begin{equation}
 -\log G_\mu(\rho)=\gamma\frac{1-\rho^2}
                               {1-2\rho\cos\theta+\rho^2},
 \qquad G_\mu'(1)=\frac{\gamma}{1-\cos\theta}.
 \label{eq:pair-kernels-reference}
\end{equation}
At $\theta=\pi$ the two atoms coincide at $-1$. For a normalized
regular factor $P$ with finite inventory and a real singular
factor $G$ normalized at one with finite angular derivative,
the inventory identity gives
\begin{equation}
 A_\rho(PG)=A_\rho(P)+G'(1)-cP(\rho)\{1-G(\rho)\}.
 \label{eq:singular-inventory-identity}
\end{equation}
The factor $G$ records a limit of outer responses. The implemented
timing factor and the forecast error of the limiting filter are
specified in Appendix~\ref{sec:outer-sequence-singular-measure}.

\subsection{Exact Inventory--Forecast Frontiers}
\label{app:exact-frontiers}

\subsubsection{Demand Recovery under FI}
\label{app:fi-frontiers}
\label{sec:org_app_ar1_invertibility}

The MA(1) FI rule in \Cref{prop:org_ma1_fi_frontier} recovers
demand exactly when $\sigma\geq\sigma_\epsilon/2$, including the
boundary zero at $-1$.

\begin{proposition}[Recoverability of the AR(1) FI order]
\label{prop:org_ar1_fi_invertibility}
Let $x=\min\{1-\rho^2,\sigma/\sigma_\epsilon\}$. The FI-optimal order
recovers demand in the mean-square sense exactly when
\begin{equation}
 x\geq x_{\min}(\rho):=\frac{1+\rho-2\rho^3}{2(1+\rho)}.
 \label{eq:org_ar1_invertibility_threshold}
\end{equation}
For $\rho\geq-1/2$ this is equivalent to
$\sigma\geq\sigma_\epsilon x_{\min}(\rho)$. For $\rho<-1/2$, recovery
fails at every allowance.
\end{proposition}

At $\rho=-1/2$, the plateau coefficient is $x_{\min}(-1/2)=3/4$.
The corresponding boundary zero at $-1$ permits mean-square recovery.

\subsubsection{The MA(1) NS Frontier}
\label{app:ma1-ns-frontier}

For the same complete order filter and innovation scale, replacing
i.i.d.\ demand with normalized MA(1) demand changes only the
contemporaneous inventory coefficient. The supplier's order-only
forecast error stays the same. The i.i.d.\ frontier and its attainment
properties therefore transfer to MA(1).
\paragraph{The MA(1) frontier and feasible policies.}
\label{sec:proof-ma1-ns-frontier}

\begin{theorem}[MA(1) NS frontier]
\label{nsproof:thm:ma}
For $p\geq1/2$ and $s=\sigma/\sigma_\epsilon>0$,
\begin{equation}
 \frac{\Sigma_{\mathrm{NS}}^2(\sigma)}{\sigma_\epsilon^2}
 =
 \begin{cases}
 \displaystyle p^2+\frac14-\frac12\log(2s), & 0<s<\frac12,\\[3pt]
 p^2+[1-s]_+^2, & s\geq\frac12 .
 \end{cases}
 \label{nsproof:eq:ma-frontier}
\end{equation}
The first branch is an unattained infimum. The second is attained
by $x+(1-x)z$ with $x=\min\{1,s\}$.
\end{theorem}

For $0<s<1/2$, set $Q_\star=(1+z)/2$ and use the feasible sequence
\begin{equation}
 Q_r(z)=Q_\star(z)e^{h_r(z)},\qquad
 h_r(z)=-\gamma\frac{1-z}{1+rz},\qquad
 \gamma=-\log(2s),\qquad 0<r<1.
 \label{nsproof:eq:ma-sequence}
\end{equation}

Each $Q_r$ is outer and has actual NS RMSFE $\sigma$. As $r\uparrow1$,
inventory variance tends to \eqref{nsproof:eq:ma-frontier}. The
limiting filter is $Q_\star G_\gamma$, with singular inner factor
$G_\gamma$ from \eqref{eq:singular-policy-example}. Its actual NS
RMSFE is $\sigma_\epsilon/2$.

\paragraph{The i.i.d.\ specialization and the MA(1) shift.}
\label{app:iid-ns-benchmark}

The i.i.d.\ frontier is obtained by setting $p=1$ in
\eqref{nsproof:eq:ma-frontier}, or equivalently by setting $\rho=0$
in Theorem~\ref{thm:global}. Write $R_T=(zT-1)/(1-z)$ for the i.i.d.\
inventory filter. For an admissible $\tilde\psi=QM$,
\begin{equation}
 \|R_{QM}\|_{H^2}^2=\|R_Q\|_{H^2}^2+M'(1).
 \label{nsproof:eq:iid-inner}
\end{equation}
Here $M'(1)$ is the angular derivative of the normalized inner
factor. It is nonnegative and is zero only for $M\equiv1$.
An infinite angular derivative gives infinite inventory variance.

\begin{lemma}[Sharp i.i.d.\ outer variational bound]
\label{nsproof:lem:iid-outer}
For an admissible outer order filter $Q$,
\begin{equation}
 \left\|\frac{zQ-1}{1-z}\right\|_{H^2}^2
 \geq \frac54-\frac12\log\{2Q(0)\}.
 \label{nsproof:eq:iid-variation}
\end{equation}
Equality holds only for $Q_\star(z)=(1+z)/2$.
\end{lemma}

\begin{lemma}[Exact MA(1)--i.i.d.\ shift]
\label{nsproof:lem:ma-shift}
The i.i.d.\ and MA(1) problems have identical feasible complete
order filters at every NS forecast allowance. For each such filter,
the NS forecast error is the same under both demand laws and
$\sigma_{I,\mathrm{MA(1)}}^2-\sigma_{I,\mathrm{iid}}^2
=\sigma_\epsilon^2(p^2-1)$.
\end{lemma}

\subsubsection{Finite-Dimensional Characterization of the AR(1) NS Problem}
\label{app:ar1-finite-characterization}

For stationary AR(1) demand and $s=\sigma/\sigma_u>0$, the outer
infimum in \eqref{eq:exact-outer} equals the attained compactified
minimum:
\begin{equation}
 \inf_{F\in\mathcal O_s}J_\rho(F)
 =
 \min_{(P,G_\mu)\ \mathrm{compactified}}J_\rho(PG_\mu).
 \label{eq:compactification-equality}
\end{equation}
The compactified program allows $F=PG_\mu$, with $P$ a normalized
real outer factor of finite inventory and $G_\mu$ a real singular
factor normalized at one with finite angular derivative there.
The cap is $P(0)e^{-\gamma}\leq s$.
By \Cref{prop:ar1-one-cycle-concentration}, a minimizer can be selected
with all mass on one symmetric pair at $e^{\pm i\theta}$.
\begin{lemma}[The attained outer part is MA(2)]
\label{lem:ma2}
Fix $\rho\in(-1,1)$ and a minimizer of the compactified
program \eqref{eq:compactification-equality}. Its outer component
has degree at most two.
\end{lemma}

Thus write $P=P_{a,b}$, where $P_{a,b}(z)=a+(1-a-b)z+bz^2$.
Set $\eta=G_\mu(\rho)=\exp\{-\gamma(1-\rho^2)/(1-2\rho\cos\theta+\rho^2)\}$
by \eqref{eq:pair-kernels-reference}. The singular inventory identity
\eqref{eq:singular-inventory-identity} and the timing reduction give
the exact program
\begin{equation}
\begin{aligned}
 \frac{\Sigma_{\mathrm{NS},\rho}^2(\sigma)}{\sigma_\epsilon^2}
 =\min_{a,b,\gamma,\theta}\Bigg\{
 & A_\rho(P_{a,b})+\frac{\gamma}{1-\cos\theta}\\
 &-cP_{a,b}(\rho)(1-\eta)-h_\rho(P_{a,b}(\rho)\eta)
 \Bigg\}.
\end{aligned}
\label{eq:ar1-finite-angle-program}
\end{equation}
The constraints are $a\geq1/4$, $1/2-a\leq b\leq a$,
$\gamma\geq0$, $0<\theta\leq\pi$, and $ae^{-\gamma}\leq s$.
When $\gamma=0$, $\eta=1$ and the angle has no effect.
Appendix~\ref{sec:outer-sequence-singular-measure} gives the
implemented policies and the criterion for attainment of the
original frontier.

\subsubsection{AR(1): Mild Reversal and Persistence}
\label{app:ar1-mild-frontier}

Define
\begin{align}
 q_\rho(\gamma)
 &:=
 \frac{1+\rho-2\rho^3e^{-k\gamma}}
      {2(1-\rho^2)},                                      \label{eq:q-rho}\\
 s_{\rm tr}(\rho)
 &:=
 q_\rho(0)
 =
 \frac{1+\rho-2\rho^3}{2(1-\rho^2)},                       \label{eq:s-tr}\\
 I_\rho(q,\gamma)
 &:=
 2(1-\rho)q^2
 -\{3-\rho-2\rho^2e^{-k\gamma}\}q
 +\frac{\gamma}{2}
 +C_{\rho,\gamma},                                        \label{eq:gcp-I-def}\\
 C_{\rho,\gamma}
 &:=
 \frac{(1-\rho)(2\rho+3)^2}{4(1+\rho)}
 -\frac{\rho^3}{1-\rho}\{1-e^{-k\gamma}\}.                 \label{eq:gcp-C-def}
\end{align}

\begin{theorem}[Global AR(1) NS frontier]
\label{thm:global}
Fix $-1/2\leq\rho<1$. For $q\geq1/4$, write
$P^{\mathrm{alt}}_q(z)=(1+z)[q+(1/2-q)z]$.

\begin{enumerate}[label=(\roman*)]
\item If \(0<s<s_{\rm tr}(\rho)\), there is a unique
      \(\gamma_s>0\) satisfying
      \begin{equation}
       se^{\gamma_s}=q_\rho(\gamma_s).
       \label{eq:transition}
      \end{equation}
      With \(q_s:=q_\rho(\gamma_s)\),
      \begin{equation}
       \frac{\Sigma_{\mathrm{NS},\rho}^2(\sigma)}{\sigma_\epsilon^2}
       =
       I_\rho(q_s,\gamma_s).
       \label{eq:low-frontier}
      \end{equation}
      The compactified global minimizer has
      $P^\star=P^{\mathrm{alt}}_{q_s}$ and $G^\star=G_{\gamma_s}$,
      with mass $\gamma_s$ at the alternating cycle
      ($\mu=\gamma_s\delta_\pi$) and trivial implemented timing
      ($t^\star=0$). The value is an unattained infimum. It is
      approached by $\tilde\psi_r=\psi_\rho P^\star G_r$, where $G_r$
      is the alternating-cycle outer regularizer in
      Appendix~\ref{sec:outer-sequence-singular-measure} and
      $r\uparrow1$.

\item If \(s\geq s_{\rm tr}(\rho)\), the FI optimizer is
      outer and
      \begin{equation}
       \Sigma_{\mathrm{NS},\rho}^2(\sigma)
       =
       \Sigma_{\mathrm{FI},\rho}^2(\sigma)
       =
       \sigma_\epsilon^2(1-\rho)^2
       +\NSpos{\sigma_\epsilon(1-\rho^2)-\sigma}^{\,2}.
       \label{eq:high-frontier}
      \end{equation}
      The attaining rule is $\tilde\psi^\star=\psi_\rho P_{a,b}$ with
      $a=\min\{s,1+\rho\}$ and $b=\rho(a-1-\rho)$.
\end{enumerate}
\end{theorem}

In physical units the
transition allowance is
$\sigma_u s_{\rm tr}(\rho)=\sigma_\epsilon x_{\min}(\rho)$.

\begingroup
\providecommand{\D}{}
\providecommand{\T}{}
\providecommand{\R}{}
\providecommand{\Vminus}{}
\providecommand{\Vpair}{}
\providecommand{\Vzero}{}
\providecommand{\Vsl}{}
\renewcommand{\D}{\mathbb D}
\renewcommand{\T}{\mathbb T}
\renewcommand{\R}{\mathbb R}
\renewcommand{\eps}{\varepsilon}
\renewcommand{\cV}{\mathcal V}
\renewcommand{\Vminus}{V_{-}}
\renewcommand{\Vpair}{V_{\mathrm{pair}}}
\renewcommand{\Vzero}{V_{0}}
\renewcommand{\Vsl}{V_{\mathrm{sl}}}
\subsubsection{AR(1): Strong Demand Reversal}
\label{sncheck:sec:strong-negative-ar1-regime-check}

For $-1<\rho<-1/2$, retain the normalized allowance
$s=\sigma/[\sigma_\epsilon(1-\rho)]$ and the notation
$k$, $c$, $A_\rho$, and $h_\rho$ from
Appendix~\ref{app:appendix-notation}.
The compactified finite program attains
$\cV_\rho(s)=\Sigma^2_{\mathrm{NS}}(\sigma)/\sigma_\eps^2$
by \eqref{eq:compactification-equality}.

\begin{theorem}[Exact strong-negative three-family frontier]\label{sncheck:thm:main}
For every $-1<\rho<-1/2$ and $s>0$,
\begin{equation}\label{sncheck:eq:main-envelope}
  \cV_\rho(s)
  =\min\{\Vminus(\rho,s),\Vpair(\rho,s),\Vzero(\rho,s)\}.
\end{equation}
The three family values are defined in
Section~\ref{sncheck:sec:family-values}. Attainment, including ties between families, is characterized in
Appendix~\ref{sec:outer-sequence-singular-measure}.
\end{theorem}

\paragraph{Family values and filter coordinates.}
\label{sncheck:sec:family-values}

For the regular polynomial $P_{a,b}$, compute
\begin{align}
 p_\rho(a,b)
 &=P_{a,b}(\rho)
   =\rho+(1-\rho)(a-\rho b),                                     \label{sncheck:eq:pab}\\
 A_\rho(P_{a,b})
 &= k\left[
 a^2-2\rho ab-2(1+\rho)a+b^2+2\rho(1+\rho)b+2(1+\rho)
 \right].                                               \label{sncheck:eq:Aab}
\end{align}
\paragraph*{Atom at $-1$.}

On the lower Jury face, write $P_a^-(z)=a+z/2+(1/2-a)z^2$ and
$p_a^-=(1+\rho)[(1-\rho)a+\rho/2]$.
For $a\geq\max\{s,1/4\}$, set $\eta_a^-=(s/a)^k$.
The endpoint family value is
\begin{equation}\label{sncheck:eq:Vminus}
 \Vminus(\rho,s)=
 \min_{a\ge\max\{s,1/4\}}
 \left\{
 A_\rho(P_a^-)
 +\frac12\log\frac as
 -c p_a^-(1-\eta_a^-)
 -h_\rho(p_a^-\eta_a^-)
 \right\}.
\end{equation}

\paragraph*{Matched conjugate pair.}

On the upper Jury face, write $P_a^+(z)=a+(1-2a)z+az^2$ and
$p_a^+=\rho+(1-\rho)^2a$.
For $a\geq\max\{s,1/4\}$, set $m_a^+=a(1-\rho^2)/p_a^+$ and
$\eta_a^+=(s/a)^{m_a^+}$.
The matched-pair value is
\begin{equation}\label{sncheck:eq:Vpair}
 \Vpair(\rho,s)=
 \min_{a\ge\max\{s,1/4\}}
 \left\{
 A_\rho(P_a^+)+2a\log\frac as
 -c p_a^+(1-\eta_a^+)
 -h_\rho(p_a^+\eta_a^+)
 \right\}.
\end{equation}
The relation $2a\ell=1$ means that the singular atoms occur at the two
unit-circle zeros of $P_a^+$.

\paragraph*{No singular mass.}

The zero-mass value is
\begin{equation}\label{sncheck:eq:Vzero}
 \Vzero(\rho,s)=
 \min_{\substack{1/4\le a\le s\\1/2-a\le b\le a}}
 \{A_\rho(P_{a,b})-h_\rho(p_\rho(a,b))\},
\end{equation}
with $\Vzero(\rho,s)=+\infty$ for $s<1/4$.

In the two concentration families $\gamma=\log(a/s)$.
The endpoint uses $\theta=\pi$ and the pair uses
$\cos\theta=1-1/(2a)$. Their $\eta$ is $G_\mu(\rho)$.
For any minimizing family, the implemented timing is obtained using
the point evaluation and Blaschke construction in
\Cref{sec:outer-sequence-singular-measure}. At zero mass use
$F=P_{a,b}$; at positive mass evaluate timing at each feasible outer
approximant.

\paragraph{Analytical restrictions.}
Define $f_\rho(q)=q^3+\rho^3 q+\rho^2(1+\rho)$. The onset
threshold is the unique solution of $-4\rho^5=27(1+\rho)^2$ in
$(-1,-1/2)$, with value
\begin{equation}\label{sncheck:eq:Rsn}
 \rho_{\mathrm{sn}}=-0.787904321472241\ldots.
\end{equation}

\begin{corollary}[Exact pair exclusion]\label{cor:strong-reversal-pair-exclusion}
For $\rho_{\mathrm{sn}}\leq\rho<-1/2$, a nondegenerate
positive-mass matched-pair family cannot be a strict winner.
Hence $\cV_\rho(s)=\min\{\Vminus(\rho,s),\Vzero(\rho,s)\}$.
\end{corollary}

When $-1<\rho<\rho_{\mathrm{sn}}$, let $q_-(\rho)<q_+(\rho)$ be the two positive roots of
$f_\rho(q)=0$.  The larger-root zero-mass endpoint is
\begin{equation}\label{sncheck:eq:a-plus}
 a_+(\rho)=\frac{-\rho+q_+(\rho)^2}{(1-\rho)^2}<\frac{-\rho}{1-\rho}<\frac12.
\end{equation}
Any strict positive-mass matched-pair winner is analytically impossible for
$s\ge a_+(\rho)$.

For every fixed $-1<\rho<-1/2$, the alternating-cycle family is the
unique strict winner at sufficiently small forecast allowances.
At $s\geq1/2$, the zero-mass family is optimal.

\paragraph{When the FI and NS Inventory Frontiers Coincide}
\label{app:ar1-fi-ns-coincidence}
\label{sec:vois-recovery-feasibility}

\begin{proposition}[Strong-reversal FI--NS plateau]\label{nsproof:thm:ar-high}
For $-1<\rho<-1/2$ the FI order-up-to rule is feasible under NS
exactly when $\sigma\geq\sigma_\epsilon(-\rho)(1-\rho)$
(equivalently $s\geq-\rho$). It then attains
$\Sigma_{\mathrm{NS}}^2(\sigma)=\Sigma_{\mathrm{FI}}^2(\sigma)
=\sigma_\epsilon^2(1-\rho)^2$.
\end{proposition}

\endgroup

\subsubsection{Attainment and feasible replenishment policies}
\label{sec:outer-sequence-singular-measure}

\begin{proposition}[Attainment criterion]
\label{prop:ar1-ns-attainment}
The original NS frontier is attained exactly when at least one
compactified minimizer has zero singular mass. If every compactified
minimizer has positive mass, feasible policies approach the frontier
and the infimum is unattained.
\end{proposition}

Thus a tie between a zero-mass and a positive-mass family still
permits attainment through the zero-mass optimizer. In the mild
range the minimizing mass is positive below $s_{\rm tr}(\rho)$ and
zero at and above it. In the strong range attainment holds exactly
when the zero-mass family wins or ties in \eqref{sncheck:eq:main-envelope}.

For positive mass, write the support points as $\zeta_j\ne1$ with
weights $w_j$ satisfying $\sum_j w_j=\gamma$. For $0<r<1$ sufficiently
close to one, set
\begin{equation}
 \label{eq:ar1-outer-regularizer}
 \begin{gathered}
 \mathcal H_r(z)=\sum_jw_j\frac{\zeta_j+rz}{\zeta_j-rz},
 \\ c_r=\frac{\gamma}{\gamma-\mathcal H_r(1)},
 \qquad G_r(z)=\exp\{-c_r[\mathcal H_r(z)-\mathcal H_r(1)]\}.
 \end{gathered}
\end{equation}
Use $F_r=PG_r$; at zero mass use $F=P$. The regularization preserves
$F_r(1)=1$ and $F_r(0)=P(0)e^{-\gamma}$ and concentrates attenuation
as $r\uparrow1$. At $\zeta=-1$ it reduces to
$G_r(z)=\exp\{-\gamma(1-z)/(1+rz)\}$.

For the complete rule $\tilde\psi_r=\psi_\rho F_r M_r$, set
$\tau_r=2|\rho|\sqrt{F_r(\rho)}/(1+\rho)$.
When $\tau_r\leq1$, take $M_r\equiv1$.
Otherwise, set $m_r=2/\tau_r-1$ and
$a_r=(\rho-m_r)/(1-\rho m_r)$, and use $M_r(z)=B_{a_r}(z)$.
Apply the same timing choice to $F=P$ at zero mass. With the timing
choice above, the feasible policy has normalized inventory variance
$A_\rho(F_r)-h_\rho(F_r(\rho))$, which converges to
$A_\rho(PG_\mu)-h_\rho(P(\rho)G_\mu(\rho))$.
A positive mass $\gamma$ records the difference between the limiting
logarithmic magnitude average $\log P(0)$ and the limit's log
constant coefficient $\log P(0)-\gamma$. In each approximant
$F_r=PG_r$, the supplier's NS RMSFE is
$\sigma_\epsilon(1-\rho)P(0)e^{-\gamma}$. In the limiting complete
rule, the canonical outer factor is $\psi_\rho P$, since $G_\mu$
and any limiting timing factor are inner. Its actual NS RMSFE is
$\sigma_\epsilon(1-\rho)P(0)$, as in Appendix~\ref{sec:proof-ma1-ns-frontier}
for the one-atom MA(1) example. The positive-mass global profiles
bind the compactified cap, so their limits exceed the original
forecast allowance.

\Cref{prop:ar1-singular-support-outer-root-matching} identifies the
unit-circle zeros of the regular polynomial with the concentration
targets on the positive-mass branches.
 
\subsection{Optimal Operating Costs}
\label{sec:vois-calculations}

\providecommand{\pos}[1]{\left[#1\right]_+}
\providecommand{\FI}{\mathrm{FI}}
\providecommand{\NS}{\mathrm{NS}}
\providecommand{\VoIS}{\operatorname{VoIS}}

This appendix supports Section~\ref{sec:econsetup-vois-selection}.
It establishes when optimized costs coincide, calculates the gain from
sharing, and compares the operating benchmarks in the numerical
illustrations.

\subsubsection{Economic Scalarization}
\label{app:econderive-frontier}

\begin{proposition}[Economic scalarization]
\label{prop:econderive-equivalence}
For $K_I,K_S>0$ and the allowance frontier in \eqref{eq:econsetup-frontier},
\begin{equation}
 \inf_{\widetilde\psi\in\widetilde\Psi}
 \{K_I\sigma_I(\widetilde\psi)+K_Ss_X(\widetilde\psi)\}
 =\inf_{\sigma\geq0}\{K_I\Sigma_X(\sigma)+K_S\sigma\}.
 \label{eq:vois-weighted-cost-appendix}
\end{equation}
The equality does not require an attaining policy. An empty feasible set has frontier value $+\infty$.
\end{proposition}
An attained joint optimum uses its actual forecast risk as the allowance.
For an unattained frontier point, evaluate operating cost with the
actual risks of the feasible approximating policies.

The cost ratio $\kappa=K_I/K_S$ determines normalized cost
\begin{equation}
 \bar C_X^*(\kappa)=C_X^*/K_S
 =\inf_{\sigma\geq0}\{\kappa\Sigma_X(\sigma)+\sigma\}.
 \label{eq:econderive-normalization}
\end{equation}
Multiplying by $K_S$ restores monetary units. At an interior
differentiable optimum, $-\Sigma_X'(\sigma^*)=1/\kappa$ equates the
marginal inventory benefit of a higher allowance with its forecast cost.
The infimum formulation also covers endpoints, corners, and unattained
optima.

\subsubsection{Computing Optimized Costs under FI and NS}
\label{sec:VoIS_MA1_normalized}

\paragraph{A common FI calculation.}
\label{sec:org_app_weighted_cost}

Both demand families have an FI frontier of the form
$\Sigma_{\mathrm{FI}}(\sigma)=\sqrt{a^2+[b-\sigma]_+^2}$, with $a,b>0$.
Let $\kappa_0=\sqrt{a^2+b^2}/b$. The optimal allowance and inventory standard deviation are
\begin{equation}
 (s_{\mathrm{FI}}^\star,\sigma_{I,\mathrm{FI}}^\star)=
 \begin{cases}
 (0,\sqrt{a^2+b^2}),&0<\kappa\leq\kappa_0,\\[2pt]
 \displaystyle\left(b-\frac{a}{\sqrt{\kappa^2-1}},
                    \frac{a\kappa}{\sqrt{\kappa^2-1}}\right),&\kappa>\kappa_0.
 \end{cases}
 \label{eq:common-fi-coordinates}
\end{equation}
The normalized optimal cost is therefore
\begin{equation}
 \frac{C_{\mathrm{FI}}^*}{K_S}=
 \begin{cases}
 \kappa\sqrt{a^2+b^2},&
 \kappa\leq\sqrt{a^2+b^2}/b,\\
 b+a\sqrt{\kappa^2-1},&
 \kappa>\sqrt{a^2+b^2}/b.
 \end{cases}
 \label{eq:fi-cost}
\end{equation}
For MA(1), $(a,b)=\sigma_\epsilon(\psi_0,1)$; for AR(1),
$(a,b)=\sigma_\epsilon(1-\rho,1-\rho^2)$.

\paragraph{NS cost for MA(1)}

\begin{proposition}[MA(1) cost optimum]
\label{prop:org_ma1_vois}
For $p=\psi_0\geq1/2$, let
$\kappa_1(p)=\kappa_{\mathrm{MA}}(p)=\sqrt{1+4p^2}$.
When $\kappa<\kappa_1(p)$, the optimal NS allowance lies below
$\sigma_\epsilon/2$ and the optimized cost is an unattained infimum.
At equality, the optimum lies at the breakpoint.
Above the cutoff, FI and NS share the same interior cost-minimizing
coordinates.
\end{proposition}

Below $\kappa_1(p)$, solve the scalar first-order condition from
Proposition~\ref{prop:org_ma1_vois} for the actual forecast allowance
$0<\sigma<\sigma_\epsilon/2$:
\begin{equation}
 \sigma\sqrt{1+4p^2-\log(4\sigma^2/\sigma_\epsilon^2)}
 =\frac{\kappa\sigma_\epsilon}{2}.
 \label{eq:org_ma1_ns_foc}
\end{equation}
The cost infimum is $K_I\Sigma_{\mathrm{NS}}(\sigma)+K_S\sigma$ using
\eqref{nsproof:eq:ma-frontier}. At and above the cutoff the common
cost is given by \eqref{eq:fi-cost}.

\paragraph{NS cost for AR(1)}
\label{sec:ar1-vois-full-range}

Use $s=\sigma/[\sigma_\epsilon(1-\rho)]$ and
$v_X(\rho,s)=\Sigma_X^2(\sigma)/\sigma_\epsilon^2$. The
normalized cost is
\begin{equation}
 c_X^*=\frac{C_X^*}{K_S\sigma_\epsilon}
 =\inf_{s\geq0}\{\kappa\sqrt{v_X(\rho,s)}+(1-\rho)s\},
 \qquad v_{\mathrm{NS}}(\rho,0)=+\infty.
 \label{eq:normalized-cost}
\end{equation}
The FI endpoint at zero is feasible. NS forecast error is strictly
positive for every admissible order because $Q(0)>0$. For NS use
Theorem~\ref{thm:global} when $\rho\geq-1/2$ and
Theorem~\ref{sncheck:thm:main} when $\rho<-1/2$. Thus the
cost calculation minimizes one scalar objective in $s$ with
frontier values from Appendices~\ref{app:ar1-mild-frontier} and
\ref{sncheck:sec:strong-negative-ar1-regime-check}.
Section~\ref{app:vois-supp-conventions} gives the evaluation procedure.

\paragraph{Numerical evaluation of optimized costs.}
\label{app:vois-supp-conventions}

Evaluate FI directly using \eqref{eq:fi-cost}. For MA(1) below
the sharing cutoff, bracket the root of \eqref{eq:org_ma1_ns_foc}
on $(0,\sigma_\epsilon/2)$ and use the NS frontier in
\eqref{nsproof:eq:ma-frontier}. At and above the cutoff, use the
common FI cost.

For $-1/2\leq\rho<1$, evaluate each low-allowance AR(1) frontier
point by solving \eqref{eq:transition} for $\gamma_s$.
On the common FI branch, the optimal allowance is the FI
minimizer projected onto $[s_{\rm tr}(\rho),1+\rho]$ in units of
$s=\sigma/\sigma_u$. Under strong reversal, evaluate the three
family minima in \eqref{sncheck:eq:main-envelope} at each allowance.
Include $a=\max\{s,1/4\}$ in the two scalar family searches and
expand their upper bounds if needed. Evaluate the zero-mass family
over its Jury polygon when $s\geq1/4$.

In the one-dimensional AR(1) cost search, refine sampled local
minima of \eqref{eq:normalized-cost} and compare them with the
relevant endpoints and family switches. Include the mild-side
transition on the common branch. Under strong reversal, search up
to $s=-\rho$, which attains the inventory floor, and include
$s=1/4$, $s=1/2$, and the applicable switches in
Section~\ref{app:ar1-map-status}. Use a log-spaced grid near zero
and lower the search bound if its cost competes with the interior
minimum. On unattained branches, report the limiting inventory
cost and the forecast cost of the feasible approximants.

\subsubsection{Optimal replenishment with demand recovery}
\label{sec:vois-recovery-benchmark}

For the AR(1) design in Proposition~\ref{prop:vois-recovery-lower-bound},
let $\sigma_I$ denote the inventory standard deviation of
$H_{\mathrm{rec}}^{\mathrm{lim}}$. The inventory identity
\eqref{eq:singular-inventory-identity} gives
\begin{equation}
 \frac{\sigma_I^2}{\sigma_\epsilon^2}
 =A_\rho(P_{a,b})+\frac{\gamma}{2}
 -\frac{2\rho^2}{1-\rho^2}P_{a,b}(\rho)
  \left(1-e^{-\gamma(1-\rho)/(1+\rho)}\right).
 \label{eq:vois-recovery-inventory}
\end{equation}
At a positive forecast allowance $\sigma$, minimize this inventory
variance over $a+b\geq1/2$, $b\leq a$, and $\gamma\geq0$ subject to
$\sigma_\epsilon(1-\rho)a e^{-\gamma}\leq\sigma$.
For the cost benchmark, minimize
$\kappa\sigma_I+\sigma_\epsilon(1-\rho)ae^{-\gamma}$
over the same filter parameters without a forecast allowance. This is
the cost in units of $K_S$. The forecast term in both optimizations
is the RMSFE of the recovery-preserving rules approaching the design.

The recovery requirement sets $M\equiv1$ in the implemented policy.
With strong reversal, the recovery-constrained program concentrates at $-1$
at an optimum with positive mass. The unrestricted NS benchmark
also optimizes timing and can select an intermediate cycle.
The difference $C_{\mathrm{rec}}^*-C_{\mathrm{NS}}^*$ measures the
operating cost of imposing demand recovery.
For $-1/2\leq\rho<1$, Theorem~\ref{thm:global} gives the
unrestricted NS frontier using recovery-preserving rules or sequences,
so it also gives the recovery-constrained frontier. With
$s=\sigma/[\sigma_\epsilon(1-\rho)]$, the low branch
$0<s<s_{\rm tr}(\rho)$ uses $a=q_s$ and $b=1/2-q_s$ with
$\gamma=\gamma_s$ from \eqref{eq:transition}. The high branch uses
$\gamma=0$, $a=\min\{s,1+\rho\}$, and $b=\rho(a-1-\rho)$,
as in the proof of Theorem~\ref{thm:global}(ii).

For any minimizing $(a,b,\gamma)$, implement
$H_{\mathrm{rec},r}=P_{a,b}G_r$ with the alternating-cycle regularizer
in \Cref{sec:outer-sequence-singular-measure}. Its actual NS RMSFE is
$\sigma_u a e^{-\gamma}$. At zero mass use $P_{a,b}$ directly.
For positive mass the limiting inventory variance is
\eqref{eq:vois-recovery-inventory} and the limiting filter itself has
NS RMSFE $\sigma_u a$.

\paragraph{Strict inventory gap under strong reversal.}
\label{app:vois-recovery-inventory-gap}
For each fixed $-1<\rho<-1/2$, there is a constant $d_\rho>0$
such that
\begin{equation}
 \inf_{\text{feasible demand-recovering policies}}\sigma_I
 \geq \sigma_u\sqrt{1+d_\rho^2}>\sigma_u.
 \label{eq:vois-recovery-inventory-gap}
\end{equation}
The lower bound applies at every forecast allowance and along every
sequence of feasible demand-recovering policies. Order-up-to attains
inventory standard deviation $\sigma_u$, so the strict gap makes
its NS operating cost smaller than the optimized recovery-preserving
cost for sufficiently large $\kappa$.

\subsection{Evaluation of the AR(1) Regime Map}
\label{app:ar1-map-status}
\label{sncheck:sec:numerics}

Figure~\ref{fig:ar1-no-sharing-regimes} plots
$\lambda=\sigma/\sigma_\epsilon=(1-\rho)s$.
For $-1/2\leq\rho<1$, the exact transition in \eqref{eq:s-tr}
separates the alternating-cycle region from the attained branch.
In plotting units it is
\[
 \lambda_{\mathrm{tr}}(\rho)=(1-\rho)s_{\mathrm{tr}}(\rho)
 =\frac{1+\rho-2\rho^3}{2(1+\rho)}.
\]

For $-1<\rho<-1/2$, compare the three optimized family values in
\eqref{sncheck:eq:main-envelope} at a common $s$. Denote the
alternating-cycle/zero-mass, alternating-cycle/pair, and pair/zero-mass
crossings by $D(\rho)$, $L(\rho)$, and $U(\rho)$, respectively.
Their defining equations, evaluated at the indicated $s$, are
\[
 \begin{aligned}
 V_-(\rho,D)&=V_0(\rho,D),\\
 V_-(\rho,L)&=V_{\mathrm{pair}}(\rho,L),\\
 V_{\mathrm{pair}}(\rho,U)&=V_0(\rho,U).
 \end{aligned}
\]
The crossing search brackets changes in the ordering of the optimized
values and refines the roots. For the upper pair crossing, the algebraic
candidate is $U=a_+(\rho)$ from \eqref{sncheck:eq:a-plus}. Its active
range in the map is determined by numerical family comparisons.
The numerical triple point is
\[
 (\rho_\star,s_\star)\simeq(-0.801188,\,0.329429),
 \qquad \lambda_\star\simeq0.593363,
\]
where all three family values tie. The observed ordering as $s$ increases
is alternating cycle, pair, then zero mass for $\rho<\rho_\star$, and
alternating cycle then zero mass for $\rho_\star<\rho<-1/2$.
At $\rho=\rho_\star$ the observed pair interval has zero width.

The analytical threshold $\rho_{\mathrm{sn}}\simeq-0.787904$
in \eqref{sncheck:eq:Rsn} excludes a strict nondegenerate pair winner
for $\rho\geq\rho_{\mathrm{sn}}$ on the strong-reversal side.
The threshold $\rho_\star$ instead identifies the numerical onset
of a globally active pair region. The crossing locations and the
reported global ordering on the strong-reversal side are numerical
findings.

For the timing overlay, the activation test at the winning
spectrum is \eqref{eq:blaschke-activation}. Inside the
alternating-cycle region, the boundary search solves
$-2\rho\sqrt{p_a^-\eta_a^-}=1+\rho$ at the minimizing $a$ in
\eqref{sncheck:eq:Vminus}. Where this root meets the numerical
family switch, the plotted activation boundary follows that
switch. The activation inequality is analytical, and its
application to the numerically selected design gives the plotted
strong-reversal boundary. 
  
\subsection{Practical Replenishment Benchmarks}
\label{app:vois-distribution-center}

We describe the evaluation of conventional smoothing rules
and provide the numerical replenishment policies and operating
costs for the illustration at $\rho=-0.9$.

\subsubsection{Order-up-to and finite-weight inventory calculation}
\label{sec:vois-operating-fixed-filters}

The NS order-up-to filter is $H_{\mathrm{OU}}(z)=0.10+0.90z$.
Its inventory SD is $\sigma_D\sqrt{1-\rho^2}$ and its NS RMSFE
is $0.90\sigma_D\sqrt{1-\rho^2}$. For a filter
$H(z)=\sum_{\ell=0}^q w_\ell z^\ell$ with unit sum, the
demand-relative inventory filter is $(zH(z)-1)/(1-z)$.
Its coefficients are $-b_j$, where $b_j=1-\sum_{\ell=0}^{j-1}w_\ell$
for $0\leq j\leq q$. Thus
\[
 \frac{\sigma_I^2}{\sigma_D^2}=\sum_{j,k=0}^q b_j b_k\,\rho^{|j-k|}.
\]
Under NS the normalized cost is
$C/(K_S\sigma_D)=\kappa\sigma_I/\sigma_D+s_{\mathrm{NS}}/\sigma_D$.

\subsubsection{Tuned moving-average, binomial, and exponential smoothing}
For a window of $n$ days, use $w_j=1/n$ for the moving average
and $w_j=2^{-(n-1)}\binom{n-1}{j}$ for the binomial rule,
$0\leq j<n$. Both filters are outer under the mean-square
recovery convention. Their normalized NS RMSFE is
$\sqrt{1-\rho^2}\,w_0$. Evaluate inventory by the finite-weight
formula above and select the window minimizing
$\kappa\sigma_I/\sigma_D+s_{\mathrm{NS}}/\sigma_D$.
The reference sweep uses $1\leq n\leq30$.

For exponential smoothing use $H(z)=\alpha/[1-(1-\alpha)z]$ with
$0<\alpha\leq1$. Put $r=1-\alpha$. The inventory response relative
to demand is $-1/(1-rz)$ and the normalized drivers are
\[
 \frac{\sigma_I^2}{\sigma_D^2}
 =\frac{1+\rho r}{(1-r^2)(1-\rho r)},\qquad
 \frac{s_{\mathrm{NS}}}{\sigma_D}=\sqrt{1-\rho^2}\,\alpha .
\]
Tune $\alpha$ by scalar minimization of the same cost, comparing
endpoints and refining brackets around sampled minima. The reference
sweep uses $10^{-7}\leq\alpha\leq1$.

\subsubsection{Complete order filters at \texorpdfstring{$\kappa=1$}{kappa = 1}}
\label{sec:vois-operating-full-filters}

For each benchmark, the order is $O_t=\bar O_t+H(L)x_t$, where
$x_t=D_t-\bar D_t$. Its full innovation response is
$\tilde\psi(z)=\psi_{-0.9}(z)H(z)$ with
$\psi_{-0.9}(z)=1.9/(1+0.9z)$. Use
$P_{a,b}(z)=a+(1-a-b)z+bz^2$ for the regular polynomial.
The following construction specifies the entire response, including
the attenuation and timing factors.

Use the cap-preserving regularizer in \eqref{eq:ar1-outer-regularizer}
for the concentration component.

\emph{NS with demand recovery.} The optimum uses
$a\simeq0.26316$, $b\simeq0.23684$, and mass
$\gamma_{\mathrm{rec}}\simeq1.68739$ at $-1$.
Apply the recovery-preserving construction in
Appendix~\ref{sec:vois-recovery-benchmark} to these coordinates.

\emph{Unrestricted NS.} Set \(P_{\mathrm{NS}}=P_{a,a}\)
with \(a\simeq0.393497346\). Use the atoms
\(\zeta_\pm=e^{\pm i\theta}\) of weight \(\gamma_{\mathrm{NS}}/2\) each,
where \(\cos\theta=1-1/(2a)\) and
\(\gamma_{\mathrm{NS}}\simeq1.077966808\).
These are the minimizing matched-pair coordinates obtained by
minimizing \eqref{eq:normalized-cost} with the full envelope in
\eqref{sncheck:eq:main-envelope}.
The selected $\sigma_I^2/\sigma_\epsilon^2$ is $5.959584438$
and the actual forecast RMSFE along the sequence is
$0.254413628\sigma_\epsilon$.
Let \(F_r=P_{\mathrm{NS}}G_{\mu_{\mathrm{NS}},r}\).
At the computed optimum the timing factor is active. For $r$ near one,
the construction in Appendix~\ref{sec:outer-sequence-singular-measure}
gives the complete rule $H_{\mathrm{NS},r}(z)=F_r(z)B_{u_r}(z)$.
The Blaschke zero tends to $u_\star\simeq-0.26586$.
The supplier's NS forecast error along either sequence is
\(\sigma_\epsilon(1-\rho)P(0)e^{-\gamma}\), using the polynomial and
mass for that sequence. In the singular limit the attenuation factor
becomes inner, giving the limiting filter itself a larger forecast
error than its approximants.

\paragraph{Inventory improvement at a fixed order spectrum.}
\label{bwd-app:timing}

For the unrestricted NS design above, compare the same feasible
outer response $F_r$ with and without its optimal Blaschke factor.
Write $y=P_{\mathrm{NS}}(\rho)G_{\mu_{\mathrm{NS}}}(\rho)$ for the
limiting point evaluation. Equation~\eqref{eq:blaschke-gain}
gives a limiting inventory variance reduction of
$h_\rho(y)\simeq6.390567$ in units of $\sigma_\epsilon^2$.
With normalized inventory variance $v\simeq5.959584$ after
retiming, the reduction in inventory standard deviation is
\[
 1-\sqrt{\frac{v}{v+h_\rho(y)}}\simeq30.5\%.
\]
In units of $\sigma_D$, inventory standard deviation converges to
$0.8062$ without retiming and $0.5601$ with retiming. Both policies
have the same order spectrum and NS forecast error at each $r$.

\emph{FI.} The zero-forecast corner of
\eqref{eq:common-fi-coordinates} and
\Cref{prop:org_ar1_fi_frontier} give
$H_{\mathrm{FI}}(z)=0.91z+0.09z^2$.

\subsubsection{Operating costs and two-stage savings}

Table~\ref{tab:vois-operating-case-benchmarks} reports costs at
$\kappa=1$ and $\kappa=4$. The recovery-preserving and unrestricted
NS entries minimize the objective in
Section~\ref{sec:vois-recovery-benchmark} and the cost over the
frontier \eqref{sncheck:eq:main-envelope}, respectively. The FI
entries use \eqref{eq:common-fi-coordinates}. The conversion from
innovation units divides by $\sigma_D/\sigma_\epsilon=\sqrt{19}$.

\begin{table}[!htbp]
 \centering
 \caption{Operating costs of replenishment policies at $\rho=-0.9$.
 The recovery-preserving NS entries and the unrestricted NS entry
 at $\kappa=1$ are cost infima. Their inventory SDs and order RMSFEs
 are limits along feasible policies.}
 \label{tab:vois-operating-case-benchmarks}
 \small
 \begin{tabular}{@{}llrrr@{}}
  \toprule
  $\kappa$ & Policy & Inventory SD & Order RMSFE & Cost \\
           & & $/\sigma_D$ & $/\sigma_D$ & $/(K_S\sigma_D)$ \\
  \midrule
  $1$ & Order-up-to (NS)           & $0.4359$ & $0.3923$ & $0.8282$ \\
      & NS with demand recovery   & $0.6200$ & $0.0212$ & $0.6412$ \\
      & Unrestricted NS           & $0.5601$ & $0.0584$ & $0.6184$ \\
      & FI                        & $0.4381$ & $0.0000$ & $0.4381$ \\
  \addlinespace
  $4$ & Order-up-to (NS)           & $0.4359$ & $0.3923$ & $2.1359$ \\
      & NS with demand recovery   & $0.5889$ & $0.0887$ & $2.4443$ \\
      & Unrestricted NS           & $0.4504$ & $0.2781$ & $2.0797$ \\
      & FI                        & $0.4381$ & $0.0000$ & $1.7523$ \\
  \bottomrule
 \end{tabular}
\end{table}

Optimizing replenishment under NS saves
$(C_{\mathrm{OU}}-C_{\mathrm{NS}}^*)/C_{\mathrm{OU}}$.
Sharing demand and reoptimizing saves a further
$(C_{\mathrm{NS}}^*-C_{\mathrm{FI}}^*)/C_{\mathrm{NS}}^*$.
Using unrounded costs, these savings are $25.3\%$ and $29.2\%$
at $\kappa=1$, and $2.6\%$ and $15.7\%$ at $\kappa=4$.
\FloatBarrier

\etocdepthtag{appendix}

\end{document}